\documentclass[onefignum,onetabnum]{siamart251216}

\usepackage{graphicx}
\usepackage[utf8]{inputenc}
\usepackage[T1]{fontenc}
\usepackage{amsmath, amssymb, mathtools, bm}
\usepackage{booktabs}
\usepackage{enumerate}
\usepackage{xcolor}
\usepackage{cleveref}

\newsiamremark{remark}{Remark}
\newsiamthm{assumption}{Assumption}
\AddToHook{env/assumption/begin}{\crefalias{theorem}{assumption}}
\crefname{assumption}{Assumption}{Assumptions}
\Crefname{assumption}{Assumption}{Assumptions}
\crefname{remark}{Remark}{Remarks}

\numberwithin{equation}{section}
\providecommand{\bx}{\boldsymbol{x}}
\newcommand{\dx}{\,\mathrm{d}\bx}
\newcommand{\E}{\mathbb{E}}
\renewcommand{\O}{\mathcal{O}}
\renewcommand{\div}{\operatorname{div}}
\newcommand{\RT}{\mathrm{RT}}
\providecommand{\U}{\mathbb{U}}
\providecommand{\V}{\mathbb{V}}
\providecommand{\T}{\mathcal{T}}
\newcommand{\osc}{\mathrm{osc}}
\newcommand{\unc}{\mathrm{unc}}
\newcommand{\aug}{\mathrm{aug}}
\newcommand{\tot}{\mathrm{tot}}
\newcommand{\rel}{\mathrm{rel}}
\DeclarePairedDelimiter{\DP}{\langle}{\rangle}
\newcommand{\sol}[1]{\mathbf{#1}}
\DeclarePairedDelimiter{\normBase}{\|}{\|}
\NewDocumentCommand{\norm}{o m}{\IfValueTF{#1}{\normBase[#1]{#2}}{\normBase{#2}}}
\newcommand{\nsk}[1]{\norm{#1}_{-1/2,\partial\T_h}}

\headers{MinRes Approximation with Small Parametric Uncertainty}{J. Perera, G.M.M. Reddy and S. Rojas}

\title{Minimum-Residual Approximation of Elliptic Partial Differential Equations with Small Parametric Uncertainty\thanks{\textbf{Updated:} December 29, 2026. \funding{This work has been partially supported by ANID through FONDECYT project 1240643 (SR), by the ANID National Doctoral Scholarship ANID-Subdirecci\'on de Capital Humano/Doctorado Nacional/2025-21250504 (JP), by the Programa de Incentivos a la Iniciaci\'on Cient\'{\i}fica (PIIC) of the Direcci\'on de Postgrado, Universidad T\'ecnica Federico Santa Mar\'{\i}a, under agreement No.~003/2026 (JP), by the National Board for Higher Mathematics (NBHM), India, under Grant No.~02011/27/2025/NBHM(R.P)/R\&D~II/9829 (GMMR), and by the National Center for Artificial Intelligence CENIA FB210017, Basal ANID.}}}

\author{
    Jorge Perera\thanks{Corresponding author: Instituto de Matem\'aticas, Pontificia Universidad Cat\'olica de Valpara\'{\i}so, Valpara\'iso, Chile, and Departamento de Matem\'atica, Universidad T\'ecnica Federico Santa Mar\'{\i}a, Valpara\'iso, Chile (\email{jorgeperera1597@gmail.com}).}
    \and
    G.M.M. Reddy\thanks{Department of Mathematics, BITS Pilani, Hyderabad Campus, Hyderabad - 500078, India (\email{gmmreddy@hyderabad.bits-pilani.ac.in}).}
    \and
    Sergio Rojas\thanks{School of Mathematics, Monash University, 9 Rainforest Walk, 3800 Melbourne VIC, Australia (\email{sergio.rojas@monash.edu}).}
}

\begin{document}

\maketitle

\begin{abstract}
We consider diffusion problems whose coefficient is a known function perturbed by a random field of small amplitude $\epsilon$, parameterized by finitely many random variables. The nominal problem, obtained by setting $\epsilon=0$, and the first-order sensitivity problems are approximated by residual minimization in a broken (primal discontinuous Petrov--Galerkin) setting, in which the skeleton flux is an additional unknown. We show that the remainder of the first-order expansion is of order $\epsilon^2$ in the norm of the trial space. Moreover, for every approximation of the nominal solution, the root-mean-square error in this norm is bounded from above by the dual norm of the nominal residual and a computable uncertainty estimator, and from below by the dual norm and a computable uncertainty indicator; similar bounds hold for first-order approximations. For finite element trial spaces with a Fortin operator, this yields a priori estimates of order $h^s+\epsilon$ for the nominal approximation and $h^s+\epsilon^2$ for the first-order approximation, and a posteriori estimates up to oscillation terms. In the case of neural networks whose skeleton flux is tied to the network, the part of the residual that is not seen by the discrete test space is bounded by a computable estimator with an explicit constant. Numerical experiments illustrate the rates and the estimators.
\end{abstract}

\begin{keywords}
Residual minimization, random coefficient, perturbation method, primal DPG method, neural networks, a posteriori error estimation
\end{keywords}

\begin{MSCcodes}
65N30, 65N15, 65C20, 35R60, 68T07
\end{MSCcodes}

\section{Introduction}

Many diffusion processes are governed by coefficients that are only partially known. The permeability of a porous medium, the conductivity of a composite or the stiffness of a biological tissue are obtained from measurements and models that carry errors, and it is natural to ask how these errors affect the solution. A common approach is to model the coefficient as a random field and to approximate statistics of the solution \cite{GhanemSpanos1991,BabuskaTemponeZouraris2004,XiuKarniadakis2002}. Sampling methods such as (multilevel) Monte Carlo \cite{CliffeGilesScheichlTeckentrup2011} are robust, but they require many solutions of the deterministic problem. Stochastic Galerkin and collocation methods \cite{BabuskaTemponeZouraris2004,BabuskaNobileTempone2007} converge fast when the solution is smooth in the parameters, but their cost grows with the number of random variables.

In many applications, however, the uncertainty is small, in the sense that the coefficient is a known function perturbed by a random term of small relative amplitude $\epsilon$. Perturbation methods are an attractive alternative in this regime \cite{KleiberHien1992}, and they have also been used for small random perturbations of the domain \cite{HarbrechtSchneiderSchwab2008}. If the solution is expanded in powers of $\epsilon$, one obtains a family of deterministic problems with the same operator. Hence, a first-order approximation with $L$ random variables requires $L+1$ deterministic solves with a single factorization, and its mean and covariance are available in closed form. Two sources of error must then be balanced, namely the spatial discretization error and the error from truncating the expansion. For conforming finite element approximations, Guignard, Nobile and Picasso \cite{GuignardNobilePicasso2016,Guignard2016Posteriori} derived a priori estimates and residual-based a posteriori estimates. Their estimator splits into a spatial part and an uncertainty part, and the latter indicates when further mesh refinement no longer reduces the error. However, the spatial part contains interpolation constants that are not known a priori, and, without calibration, these constants lead to large effectivity indices; for the Poisson problem, the values reported in \cite[App.~1.C, Table~1.15]{Guignard2016Posteriori} are $5.75$ for linear and $8.82$ for quadratic elements.

Minimum residual (MinRes) methods reduce this difficulty. In these methods, the discrete solution minimizes a dual norm of the residual over a discrete test space \cite[Sect.~2.3]{CohenDahmenWelper2012}, \cite[Th.~6.1]{DemkowiczGopalakrishnan2025}, and the Riesz representative of the residual, which is computed together with the solution, provides an error estimator \cite{CarstensenDemkowiczGopalakrishnan2014}. The discontinuous Petrov--Galerkin (DPG) method \cite{DemkowiczGopalakrishnan2011,DemkowiczGopalakrishnan2025} is a MinRes method with broken test spaces, in which the Riesz representative is computed element by element. For second-order elliptic problems, the primal DPG method \cite{Demkowicz2013Primal} introduces the normal flux on the mesh skeleton as an additional unknown, and the stability of the broken formulation is inherited from the standard one \cite{CarstensenDemkowiczGopalakrishnan2016}. Its practical version is analyzed through Fortin operators \cite{GopalakrishnanQiu2014}, and residual minimization has been extended to Banach spaces \cite{Muga2020Discretization} and to nonlinear \cite{Muga2026Residual} and semilinear problems \cite{GarciaVeraHeuerPraetorius2026}.

Residual minimization has also been used to train neural networks. Physics-informed neural networks minimize the strong residual at collocation points \cite{Raissi2019Physics}, the deep Ritz method minimizes an energy \cite{EYu2018}, deep least-squares methods minimize the $L^2$ norm of the residual of a first-order system \cite{Cai2020Deep}, and variational physics-informed neural networks measure the residual against test functions \cite{KharazmiZhangKarniadakis2019}. In robust variational physics-informed neural networks (RVPINNs), the loss is a discrete dual norm of the residual, which makes it equivalent to the error under suitable conditions \cite{Rojas2024Robust}. Führer and Rojas \cite{Fuhrer2025Posteriori} showed that, for several variational settings, the discrete dual norm must be complemented by a computable term that bounds the part of the residual not seen by the discrete test space, and that the resulting quantity bounds the error of an arbitrary trial function.

The a posteriori analysis of MinRes methods in \cite{CarstensenDemkowiczGopalakrishnan2014,Fuhrer2025Posteriori} concerns deterministic problems. For the perturbation approach, in turn, the estimator of \cite{GuignardNobilePicasso2016} contains the interpolation constants mentioned above, and the proof of a lower bound for its uncertainty part is reported as missing in \cite[Rem.~1.3.8]{Guignard2016Posteriori}. In this paper, we combine these ingredients for the diffusion problem with small parametric uncertainty described in \Cref{sec:Framework}. The nominal problem and the first-order sensitivity problems are written in the broken primal DPG form, and the analysis distinguishes between properties that hold for any trial class and properties that require a linear trial space with a Fortin operator. Our main contributions are the following.
\begin{itemize}
    \item We prove that the broken formulation of the random problem is well posed, with explicit stability constants, and that the remainder of the first-order expansion is of order $\epsilon^2$ almost surely in the norm of the trial space, with a constant that depends on the number $L$ of random variables only through the quantity $S_L$ defined in \Cref{assum:Coefficient}.
    \item For an arbitrary approximation of the nominal solution, we bound the root-mean-square error, without interpolation constants, from above by the dual norm of the nominal residual and the uncertainty estimator $\eta_\unc$ of \cite{GuignardNobilePicasso2016}, and from below by the dual norm and a computable indicator. Moreover, $\eta_\unc$ is bounded by the error in the norm of the trial space, up to an oscillation term. Similar two-sided bounds hold for first-order approximations.
    \item For finite elements, we derive a priori estimates for the nominal and first-order approximations and an a posteriori estimate with a data oscillation term of at least first order in the mesh size and a coefficient oscillation term.
    \item For neural networks whose skeleton flux is tied to the network, we bound the error by the discrete residual and an estimator of \cite{Fuhrer2025Posteriori} with an explicit constant, and define a training loss from these quantities.
\end{itemize}

\section{Problem setting and broken formulation}\label{sec:Framework}

In this section we show that the broken formulation of the random problem is well posed and expand its solution with respect to the parameter $\epsilon$ that scales the random perturbation of the coefficient.

Let $D \subset \mathbb{R}^d$, $d \in \{2,3\}$, be a bounded polyhedral Lipschitz domain, let $(\Omega,\mathcal{F},P)$ be a complete probability space and let $f \in L^2(D)$. We seek $u : D\times\Omega \to \mathbb{R}$ such that, $P$-almost surely,
\begin{equation}\label{eq:StrongProblem}
    -\div\bigl(a(\,\bullet\,,\omega)\nabla u(\,\bullet\,,\omega)\bigr) = f \quad \text{in } D, \qquad u(\,\bullet\,,\omega) = 0 \quad \text{on } \partial D.
\end{equation}
We denote by $(\,\bullet\,,\,\bullet\,)_D$ and $\norm{\,\bullet\,}_D$ the inner product and the norm of $L^2(D)$ and of $L^2(D)^d$, by $L^\infty_P(\Omega)$ the space of essentially bounded random variables, by $\E$ the expectation with respect to $P$, and by $C_{\mathtt{P}}$ the Poincaré constant of $D$, that is, $\norm{v}_D \le C_{\mathtt{P}}\norm{\nabla v}_D$ for all $v \in H_0^1(D)$. The coefficient satisfies the following assumption. In comparison with the assumptions (A1) and (A2) of \cite[Sect.~II.A]{GuignardNobilePicasso2016}, it does not require $Y_1,\dots,Y_L$ to be independent or $a_0,\dots,a_L \in W^{1,\infty}(D)$, and it replaces the uniform ellipticity assumed there by the sufficient condition (iii).

\begin{assumption}[Random coefficient]\label{assum:Coefficient}
    \begin{enumerate}[(i)]
        \item The nominal coefficient satisfies $a_0 \in L^\infty(D)$ and $0 < a_{0,\min} \le a_0 \le a_{0,\max}$ almost everywhere in $D$.
        \item There are functions $a_1,\dots,a_L \in L^\infty(D)$ and random variables $Y_1,\dots,Y_L$ in $L^\infty_P(\Omega)$ such that $a(\,\bullet\,,\omega) = a_0(\,\bullet\,) + \epsilon\sum_{j=1}^L a_j(\,\bullet\,)Y_j(\omega)$, $\E[Y_j] = 0$ and $\E[Y_iY_j] = \delta_{ij}$.
        \item Let $S_L := \sum_{j=1}^L \norm{a_j}_{L^\infty(D)}\norm{Y_j}_{L^\infty_P(\Omega)}$. There is $\overline{\epsilon} > 0$ with $\overline{\epsilon}S_L < a_{0,\min}$, and $0 \le \epsilon \le \overline{\epsilon}$.
    \end{enumerate}
\end{assumption}

By \Cref{assum:Coefficient}, $\norm{a(\,\bullet\,,\omega) - a_0}_{L^\infty(D)} \le \epsilon S_L \le \overline{\epsilon}S_L$ almost surely. Hence, the constants $a_{\min} := a_{0,\min} - \overline{\epsilon}S_L > 0$ and $a_{\max} := a_{0,\max} + \overline{\epsilon}S_L$ satisfy $a_{\min} \le a(\,\bullet\,,\omega) \le a_{\max}$ almost everywhere in $D$, almost surely, uniformly in $\epsilon \in [0,\overline{\epsilon}]$. These bounds give the stability results of \Cref{thm:WellPosedness} and \eqref{eq:StabilityH1} below, on which all the subsequent results rely. In addition, the conditions $\E[Y_j] = 0$ and $\E[Y_iY_j] = \delta_{ij}$ are used in \Cref{lem:Remainder,thm:Aposteriori,thm:AposterioriFirst,thm:APriori}.

We now introduce the broken spaces. Let $\T_h$ be a conforming, shape-regular simplicial mesh of $D$, with element diameters $h_T$ and $h := \max_{T\in\T_h}h_T$. For an integer $m \ge 0$, $\mathcal{P}_m(T)$ denotes the polynomials of degree at most $m$ on $T \in \T_h$, and $\mathcal{P}_m(\T_h)$ the space of functions whose restriction to each $T \in \T_h$ belongs to $\mathcal{P}_m(T)$. The broken test space and its norm are
\begin{equation*}
    \V := \{ v \in L^2(D) : v|_T \in H^1(T) \ \forall T \in \T_h \}, \qquad \norm{v}_\V^2 := \norm{v}_D^2 + \norm{\nabla_h v}_D^2,
\end{equation*}
where $\nabla_h$ is the element-wise gradient, and $\norm{v}_{\V(T)}$ denotes the analogous norm on a single element. Let $H(\div,D)$ be the space of fields $q \in L^2(D)^d$ with $\div q \in L^2(D)$, with norm $\norm{q}_{H(\div,D)}^2 := \norm{q}_D^2 + \norm{\div q}_D^2$. For a Hilbert space $X$ with dual $X^*$, $\DP{\,\bullet\,,\,\bullet\,}_{X^*,X}$ denotes the duality pairing between $X^*$ and $X$. The normal trace operator $\gamma_n : H(\div,D) \to \V^*$ is defined by
\begin{equation}\label{eq:TraceOperator}
    \DP{\gamma_n q, v}_{\partial\T_h} := (\div q, v)_D + (q, \nabla_h v)_D, \qquad v \in \V.
\end{equation}
On each $T \in \T_h$, the same formula defines the normal trace $q\cdot n_T \in H^{-1/2}(\partial T)$ \cite[Eq.~(4.12)]{ErnGuermond2021}, so that $\DP{\gamma_n q, v}_{\partial\T_h}$ is the sum over $T \in \T_h$ of the actions of $q\cdot n_T$ on $v|_{\partial T}$. In particular, $\gamma_n q = 0$ if and only if $q\cdot n_T = 0$ for all $T \in \T_h$, because $\V$ contains the extension by zero of every function in $H^1(T)$ and the trace operator maps $H^1(T)$ onto $H^{1/2}(\partial T)$. The space of fluxes $H^{-1/2}(\partial\T_h) := \gamma_n(H(\div,D))$ is endowed with the minimum-extension norm
\begin{equation*}
    \nsk{\hat{\xi}} := \inf\{ \norm{q}_{H(\div,D)} : q \in H(\div,D), \ \gamma_n q = \hat{\xi} \},
\end{equation*}
which therefore coincides with the norm of \cite[Eq.~(1d)]{CarstensenDemkowiczGopalakrishnan2016}.
Finally, the trial space is $\U := H_0^1(D)\times H^{-1/2}(\partial\T_h)$, with the norm given by $\norm{(w,\hat{\xi})}_\U^2 := \norm{\nabla w}_D^2 + \nsk{\hat{\xi}}^2$. The following lemma, proved in \cite[Th.~2.3]{CarstensenDemkowiczGopalakrishnan2016} for $d = 3$ and, with the same argument, in \cite[Ex.~4.4]{DemkowiczGopalakrishnan2025} for any dimension, relates the flux norm to the broken test space.

\begin{lemma}[Duality of broken spaces]\label{lem:Duality}
    For every $\hat{\xi} \in H^{-1/2}(\partial\T_h)$,
    \begin{equation*}
        \nsk{\hat{\xi}} = \sup_{v\in\V\setminus\{0\}}\frac{\DP{\hat{\xi},v}_{\partial\T_h}}{\norm{v}_\V}.
    \end{equation*}
    Moreover, a function $v \in \V$ belongs to $H_0^1(D)$ if and only if $\DP{\hat{\xi},v}_{\partial\T_h} = 0$ for all $\hat{\xi} \in H^{-1/2}(\partial\T_h)$.
\end{lemma}

The broken weak formulation of \eqref{eq:StrongProblem} is posed with the form defined, for $\sol{w} = (w,\hat{\xi}) \in \U$ and $v \in \V$, by
\begin{equation*}
    b(\sol{w},v;\omega) := (a(\,\bullet\,,\omega)\nabla w, \nabla_h v)_D - \DP{\hat{\xi},v}_{\partial\T_h},
\end{equation*}
in which $\hat{\xi}$ replaces the normal flux $\gamma_n(a(\,\bullet\,,\omega)\nabla w)$. The formulation reads: find $\sol{u}(\omega) = (u(\omega),\hat{q}(\omega)) \in \U$ such that
\begin{equation}\label{eq:BrokenProblem}
    b(\sol{u}(\omega),v;\omega) = (f,v)_D \qquad \forall v \in \V,
\end{equation}
almost surely. We write $b(\,\bullet\,,\,\bullet\,)$ when the dependence on $\omega$ is clear, and we define $b_0$, the nominal form, by replacing $a$ by $a_0$ in $b$. For $\ell \in \V^*$, we also denote by
\begin{equation}\label{eq:HminusOne}
    \norm{\ell}_{H^{-1}(D)} := \sup_{z\in H_0^1(D)\setminus\{0\}}\frac{\DP{\ell,z}_{\V^*,\V}}{\norm{\nabla z}_D} \le (1+C_{\mathtt{P}}^2)^{1/2}\norm{\ell}_{\V^*}
\end{equation}
the norm of the restriction of $\ell$ to $H_0^1(D)$, where the inequality follows from $\norm{z}_\V \le (1+C_{\mathtt{P}}^2)^{1/2}\norm{\nabla z}_D$ for $z \in H_0^1(D)$. The form $b$ is bounded. Indeed, by the Cauchy--Schwarz inequality, $\norm{\nabla_h v}_D \le \norm{v}_\V$ and the first statement of \Cref{lem:Duality}, almost surely,
\begin{equation}\label{eq:Continuity}
    |b(\sol{w},v)| \le M\norm{\sol{w}}_\U\norm{v}_\V \qquad \forall\sol{w}\in\U,\ v\in\V, \qquad M := (a_{\max}^2+1)^{1/2}.
\end{equation}
The next theorem shows that \eqref{eq:BrokenProblem} is well posed and gives an explicit stability constant. For the Laplacian, well-posedness was proved in \cite[Sect.~3]{Demkowicz2013Primal}; our proof follows the shorter argument of \cite[Ex.~3.6]{CarstensenDemkowiczGopalakrishnan2016}.

\begin{theorem}[Well-posedness]\label{thm:WellPosedness}
    Let \Cref{assum:Coefficient} hold. Moreover, let $c_{\mathtt{a}} := a_{\min}(1+C_{\mathtt{P}}^2)^{-1/2}$ and $\beta := (c_{\mathtt{a}}^{-2} + (a_{\max}/c_{\mathtt{a}}+1)^2)^{-1/2}$. Then, almost surely,
    \begin{equation}\label{eq:InfSup}
        \beta\norm{\sol{w}}_\U \le \sup_{v\in\V\setminus\{0\}}\frac{b(\sol{w},v)}{\norm{v}_\V} \qquad \forall\sol{w}\in\U,
    \end{equation}
    and, for every $\ell \in \V^*$, there is a unique $\sol{w} \in \U$ with $b(\sol{w},v) = \DP{\ell,v}_{\V^*,\V}$ for all $v\in\V$, which satisfies $\norm{\sol{w}}_\U \le \norm{\ell}_{\V^*}/\beta$. In particular, \eqref{eq:BrokenProblem} has a unique solution $\sol{u}(\omega)$, where $u(\omega)$ is the weak solution of \eqref{eq:StrongProblem} in $H_0^1(D)$ and $\hat{q}(\omega) = \gamma_n(a(\,\bullet\,,\omega)\nabla u(\omega))$.
\end{theorem}

\begin{proof}
    We apply \cite[Th.~3.3]{CarstensenDemkowiczGopalakrishnan2016}, which transfers the stability of a variational problem with test space $H_0^1(D)$ to its broken version with test space $\V$. Here, the unbroken form is $(w,v) \mapsto (a\nabla w,\nabla v)_D$ on $H_0^1(D)\times H_0^1(D)$, which is extended to $v \in \V$ by replacing $\nabla$ by $\nabla_h$, and the interface form is $(\hat{\xi},v) \mapsto -\DP{\hat{\xi},v}_{\partial\T_h}$ on $H^{-1/2}(\partial\T_h)\times\V$. We verify the assumptions of that theorem. Given $w \in H_0^1(D)$, the choice $v = w$ and $\norm{w}_\V \le (1+C_{\mathtt{P}}^2)^{1/2}\norm{\nabla w}_D$ give $(a\nabla w,\nabla w)_D \ge c_{\mathtt{a}}\norm{\nabla w}_D\norm{w}_\V$, which implies \cite[Assumption~3.1]{CarstensenDemkowiczGopalakrishnan2016}. Furthermore, if $v \in H_0^1(D)$ satisfies $(a\nabla w,\nabla v)_D = 0$ for all $w \in H_0^1(D)$, then the choice $w = v$ gives $v = 0$, so that the set defined in \cite[Eq.~(13)]{CarstensenDemkowiczGopalakrishnan2016} is $\{0\}$. Moreover, the second statement of \Cref{lem:Duality} gives \cite[Eq.~(17)]{CarstensenDemkowiczGopalakrishnan2016}, and its first statement gives \cite[Eq.~(18)]{CarstensenDemkowiczGopalakrishnan2016} with $\hat{c} = 1$; these are the two conditions of \cite[Assumption~3.2]{CarstensenDemkowiczGopalakrishnan2016}. Finally, by the Cauchy--Schwarz inequality and $\norm{\nabla_h v}_D \le \norm{v}_\V$, we have $|(a\nabla w,\nabla_h v)_D| \le a_{\max}\norm{\nabla w}_D\norm{v}_\V$ for all $w \in H_0^1(D)$ and $v \in \V$. Hence, the constant in \cite[Th.~3.3]{CarstensenDemkowiczGopalakrishnan2016} is at least $\beta$, and this theorem gives \eqref{eq:InfSup}. It also shows that $v = 0$ is the only function in $\V$ such that $b(\sol{w},v) = 0$ for all $\sol{w} \in \U$. These two properties imply that, for every $\ell \in \V^*$, the problem in the statement has a unique solution $\sol{w}$, and \eqref{eq:InfSup} gives its bound. Finally, let $u$ be the weak solution of \eqref{eq:StrongProblem} in $H_0^1(D)$. Since $\div(a\nabla u) = -f$ in the sense of distributions, $a\nabla u \in H(\div,D)$, and \eqref{eq:TraceOperator} shows that $(u,\gamma_n(a\nabla u))$ solves \eqref{eq:BrokenProblem}. By uniqueness, this pair is $\sol{u}(\omega)$.
\end{proof}

The bound of \Cref{thm:WellPosedness} controls the full norm of $\U$. For the first component alone, the coercivity of the volume term gives a bound with the sharper constant $a_{\min}$, which is used in all the estimates of the gradient error below. Let $\ell \in \V^*$ and $\sol{w} = (w,\hat{\xi}) \in \U$ satisfy $b(\sol{w},v) = \DP{\ell,v}_{\V^*,\V}$ for all $v \in \V$. By the second statement of \Cref{lem:Duality}, $\DP{\hat{\xi},w}_{\partial\T_h} = 0$, so that testing with $v = w \in H_0^1(D)$ gives $a_{\min}\norm{\nabla w}_D^2 \le (a\nabla w,\nabla w)_D = \DP{\ell,w}_{\V^*,\V}$ almost surely. Hence, \eqref{eq:HminusOne} implies that, almost surely,
\begin{equation}\label{eq:StabilityH1}
    a_{\min}\norm{\nabla w}_D \le \norm{\ell}_{H^{-1}(D)}.
\end{equation}

The proofs of \eqref{eq:Continuity}, \Cref{thm:WellPosedness} and \eqref{eq:StabilityH1} depend on the coefficient $a$ only through its bounds $a_{\min}$ and $a_{\max}$. Hence, these results hold with $a$ replaced by any deterministic coefficient in $L^\infty(D)$ with the same bounds and, with $a_{0,\min}$ and $a_{0,\max}$ in place of $a_{\min}$ and $a_{\max}$, for $b_0$. Let $M_0$ and $\beta_0$ be the resulting values of $M$ and $\beta$.

For a Hilbert space $X$, we denote by $L^2_P(\Omega;X)$ the Bochner space of strongly measurable random variables with values in $X$ and finite norm $\E[\norm{\,\bullet\,}_X^2]^{1/2}$ \cite[Def.~1.2.15]{Hytonen2016Analysis}. The next lemma shows that the solution depends continuously on the coefficient and that $\sol{u} \in L^2_P(\Omega;\U)$.

\begin{lemma}[Continuous dependence on the coefficient]\label{lem:ContinuousDependence}
    Let \Cref{assum:Coefficient} hold, let $a', a'' \in L^\infty(D)$ take values in $[a_{\min},a_{\max}]$ almost everywhere in $D$, and let $\sol{u}' = (u',\hat{q}')$ and $\sol{u}'' = (u'',\hat{q}'')$ in $\U$ be the solutions of \eqref{eq:BrokenProblem} with $a$ replaced by $a'$ and by $a''$, respectively. Then
    \begin{equation}\label{eq:ContinuousDependence}
        \beta\norm{\sol{u}' - \sol{u}''}_\U \le \norm{a' - a''}_{L^\infty(D)}\norm{\nabla u''}_D.
    \end{equation}
    If, in addition, $a_{0,\min} \le a' \le a_{0,\max}$ almost everywhere in $D$, then \eqref{eq:ContinuousDependence} holds with $\beta_0$ in place of $\beta$. Moreover, the solution $\sol{u}$ of \eqref{eq:BrokenProblem} is in $L^2_P(\Omega;\U)$ and, almost surely,
    \begin{equation}\label{eq:SolutionBound}
        \beta\norm{\sol{u}}_\U \le \norm{f}_D.
    \end{equation}
\end{lemma}

\begin{proof}
    Subtracting the equations satisfied by $\sol{u}'$ and $\sol{u}''$ shows that, for all $v \in \V$, the form $b$ with $a$ replaced by $a'$, evaluated at $(\sol{u}' - \sol{u}'',v)$, equals $((a'' - a')\nabla u'',\nabla_hv)_D$, which is at most $\norm{a' - a''}_{L^\infty(D)}\norm{\nabla u''}_D\norm{v}_\V$. Hence, \eqref{eq:InfSup} for this form, which holds with $\beta_0$ in place of $\beta$ if $a_{0,\min} \le a' \le a_{0,\max}$, gives the first two statements. For the measurability, we use the Pettis measurability theorem \cite[Th.~1.1.20]{Hytonen2016Analysis}: $\sol{u}$ is strongly measurable if it is weakly measurable and takes values almost surely in a closed separable subspace of $\U$. Let $\mathcal{Y} \subset \mathbb{R}^L$ be the product of the intervals $[-\norm{Y_j}_{L^\infty_P(\Omega)},\norm{Y_j}_{L^\infty_P(\Omega)}]$, $j = 1,\dots,L$. Given $\boldsymbol{y} = (y_1,\dots,y_L) \in \mathcal{Y}$, the coefficient $a_0 + \epsilon\sum_{j=1}^La_jy_j$ takes values in $[a_{\min},a_{\max}]$ almost everywhere in $D$, and $\Phi(\boldsymbol{y}) \in \U$ denotes the solution of \eqref{eq:BrokenProblem} with $a$ replaced by this coefficient. By \eqref{eq:ContinuousDependence}, $\Phi$ is continuous, so that $\Phi(Y_1,\dots,Y_L)$, which coincides almost surely with $\sol{u}$, is weakly measurable and takes values in the closed linear span of the compact set $\Phi(\mathcal{Y})$, which is separable. Finally, $(f,v)_D \le \norm{f}_D\norm{v}_\V$ for all $v \in \V$, so that \Cref{thm:WellPosedness} yields \eqref{eq:SolutionBound}, which implies $\sol{u} \in L^2_P(\Omega;\U)$.
\end{proof}

We now derive the first-order expansion of $\sol{u}$ with respect to $\epsilon$, which is justified in \Cref{lem:Remainder}. Let us assume for the moment that $\sol{u} = \sol{u}_0 + \epsilon\sum_{j=1}^L\sol{U}_jY_j + \O(\epsilon^2)$. Inserting this expression into \eqref{eq:BrokenProblem} and collecting the terms of order $1$ and $\epsilon$ leads us to define the nominal solution $\sol{u}_0 = (u_0,\hat{q}_0) \in \U$ and the sensitivities $\sol{U}_j = (U_j,\hat{Q}_j) \in \U$, $j = 1,\dots,L$, by
\begin{equation}\label{eq:NominalAndSensitivity}
    b_0(\sol{u}_0,v) = (f,v)_D, \qquad b_0(\sol{U}_j,v) = -(a_j\nabla u_0,\nabla_h v)_D \qquad \forall v\in\V.
\end{equation}
By \Cref{thm:WellPosedness} applied to $b_0$, these problems are uniquely solvable, since $|(a_j\nabla u_0,\nabla_h v)_D| \le \norm{a_j}_{L^\infty(D)}\norm{\nabla u_0}_D\norm{v}_\V$. Moreover, $u_0$ and $U_j$ are the weak solutions in $H_0^1(D)$ of $-\div(a_0\nabla u_0) = f$ and $-\div(a_0\nabla U_j) = \div(a_j\nabla u_0)$, and, as in the proof of \Cref{thm:WellPosedness}, $\hat{q}_0 = \gamma_n(a_0\nabla u_0)$ and $\hat{Q}_j = \gamma_n(a_0\nabla U_j + a_j\nabla u_0)$. The remainder of the first-order expansion is
\begin{equation}\label{eq:Remainder}
    \sol{R} := \sol{u} - \sol{u}_0 - \epsilon\sum_{j=1}^L\sol{U}_jY_j,
\end{equation}
which belongs to $L^2_P(\Omega;\U)$ by \Cref{lem:ContinuousDependence} and $Y_j \in L^\infty_P(\Omega)$. Since $a - a_0 = \epsilon\sum_{i}a_iY_i$, and since the definition of $b$ gives $b(\sol{w},v) = b_0(\sol{w},v) + ((a-a_0)\nabla w,\nabla_h v)_D$, the equations \eqref{eq:BrokenProblem} and \eqref{eq:NominalAndSensitivity} give, almost surely,
\begin{equation}\label{eq:RemainderEquation}
    b(\sol{R},v) = - \epsilon^2\left(\sum_{i,j=1}^L Y_iY_ja_i\nabla U_j,\nabla_h v\right)_D \qquad \forall v\in\V.
\end{equation}
Indeed, in $b(\sol{R},v)$, the term $(f,v)_D$ cancels with $b_0(\sol{u}_0,v)$, and $((a-a_0)\nabla u_0,\nabla_hv)_D$ cancels with $\epsilon\sum_jY_jb_0(\sol{U}_j,v)$, so that only $-\epsilon\sum_jY_j((a-a_0)\nabla U_j,\nabla_hv)_D$ remains. For the conforming formulation, the analogous identity is \cite[Eq.~(26)]{GuignardNobilePicasso2016}.

\section{Results for general trial classes}\label{sec:Generic}

This section contains the results that do not depend on how the nominal solution is approximated, whether by a finite element function or by a neural network.

The following lemma complements \eqref{eq:SolutionBound} with a bound for $\nabla u$ and with bounds for the sensitivities defined by \eqref{eq:NominalAndSensitivity}. For $\nabla u$, the bound is \cite[Eq.~(8)]{GuignardNobilePicasso2016}.

\begin{lemma}[A priori bounds]\label{lem:APrioriBounds}
    Let \Cref{assum:Coefficient} hold. Then, almost surely, $a_{\min}\norm{\nabla u}_D \le C_{\mathtt{P}}\norm{f}_D$. Moreover, for $j = 1,\dots,L$, both $\beta_0\norm{\sol{U}_j}_\U$ and $a_{0,\min}\norm{\nabla U_j}_D$ are bounded by $\norm{a_j}_{L^\infty(D)}\norm{\nabla u_0}_D$.
\end{lemma}

\begin{proof}
    Since $(f,z)_D \le C_{\mathtt{P}}\norm{f}_D\norm{\nabla z}_D$ for all $z \in H_0^1(D)$, the definition \eqref{eq:HminusOne} gives $\norm{(f,\,\bullet\,)_D}_{H^{-1}(D)} \le C_{\mathtt{P}}\norm{f}_D$, and \eqref{eq:StabilityH1} gives the bound of $\nabla u$. Let $F_j \in \V^*$ be the right-hand side of the problem for $\sol{U}_j$ in \eqref{eq:NominalAndSensitivity}. Then \Cref{thm:WellPosedness} for $b_0$ gives $\beta_0\norm{\sol{U}_j}_\U \le \norm{F_j}_{\V^*}$, and \eqref{eq:StabilityH1} for $b_0$ gives $a_{0,\min}\norm{\nabla U_j}_D \le \norm{F_j}_{H^{-1}(D)}$. Moreover, for all $v \in \V$, we have $|\DP{F_j,v}_{\V^*,\V}| \le \norm{a_j}_{L^\infty(D)}\norm{\nabla u_0}_D\norm{\nabla_h v}_D$. Since $\norm{\nabla_h v}_D \le \norm{v}_\V$, and since $\nabla_h v = \nabla v$ if $v \in H_0^1(D)$, both $\norm{F_j}_{\V^*}$ and $\norm{F_j}_{H^{-1}(D)}$ are at most $\norm{a_j}_{L^\infty(D)}\norm{\nabla u_0}_D$.
\end{proof}

These bounds lead to an almost sure estimate of the remainder in terms of
\begin{equation}\label{eq:KL}
    K_L := \sum_{j=1}^L\norm{Y_j}_{L^\infty_P(\Omega)}\norm{\nabla U_j}_D \le \frac{S_L}{a_{0,\min}}\norm{\nabla u_0}_D,
\end{equation}
where the inequality follows from \Cref{lem:APrioriBounds}.

\begin{lemma}[Remainder]\label{lem:Remainder}
    Let \Cref{assum:Coefficient} hold, let $\sol{R}$ be the remainder defined in \eqref{eq:Remainder}, and let $K_L$ be given by \eqref{eq:KL}. Then, almost surely, $\norm{\sol{R}}_\U \le C_{\mathtt{R}}\epsilon^2$ with $C_{\mathtt{R}} := S_LK_L/\beta$. Consequently, $\E[\norm{\sol{R}}_\U^2]^{1/2} \le C_{\mathtt{R}}\epsilon^2$. In addition, $\norm{\E[\sol{u}] - \sol{u}_0}_\U \le C_{\mathtt{R}}\epsilon^2$.
\end{lemma}

\begin{proof}
    Almost surely,
    \begin{equation}\label{eq:RemainderLoad}
        \left\|\sum_{i,j=1}^LY_iY_ja_i\nabla U_j\right\|_D \le \left(\sum_{i=1}^L|Y_i|\norm{a_i}_{L^\infty(D)}\right)\left(\sum_{j=1}^L|Y_j|\norm{\nabla U_j}_D\right) \le S_LK_L.
    \end{equation}
    Since $|(g,\nabla_hv)_D| \le \norm{g}_D\norm{v}_\V$ for $g \in L^2(D)^d$ and $v \in \V$, \eqref{eq:RemainderEquation} and \eqref{eq:RemainderLoad} give $|b(\sol{R},v)| \le \epsilon^2S_LK_L\norm{v}_\V$, and \Cref{thm:WellPosedness} gives the first bound. Finally, since $\E[Y_j] = 0$, $\E[\sol{u}] - \sol{u}_0 = \E[\sol{R}]$, and $\norm{\E[\sol{R}]}_\U \le \E[\norm{\sol{R}}_\U]$.
\end{proof}

By \eqref{eq:KL}, the constant $C_{\mathtt{R}}$ is bounded by a quantity that depends on $L$ only through $S_L$, since $\beta$ depends on $L$ only through $a_{\min}$ and $a_{\max}$, that is, through $S_L$. Hence, if $\overline{\epsilon}\sum_{j=1}^\infty\norm{a_j}_{L^\infty(D)}\norm{Y_j}_{L^\infty_P(\Omega)} < a_{0,\min}$, it is bounded independently of the number of random variables. The bound $\norm{\nabla(\E[u] - u_0)}_D = \O(\epsilon^2)$ is also obtained in the proof of \cite[Prop.~2.5]{GuignardNobilePicasso2016} in the conforming case; \Cref{lem:Remainder} also covers the flux.

We now measure the quality of an approximation $\sol{w} = (w,\hat{\xi}) \in \U$ of $\sol{u}_0$ through residuals of the nominal problem. Let $F \in \V^*$ be given by $\DP{F,v}_{\V^*,\V} := (f,v)_D$, let $B_0 : \U \to \V^*$ be given by $\DP{B_0\sol{w},v}_{\V^*,\V} := b_0(\sol{w},v)$, and let $\V_h \subset \V$ be a finite-dimensional subspace. For $\ell \in \V^*$, let $\norm{\ell}_{(\V_h)^*} := \sup_{v_h\in\V_h\setminus\{0\}}\DP{\ell,v_h}_{\V^*,\V}/\norm{v_h}_\V$. We define
\begin{gather}
    \eta(\sol{w}) := \norm{F - B_0\sol{w}}_{\V^*}, \qquad \eta_h(\sol{w}) := \norm{F - B_0\sol{w}}_{(\V_h)^*}, \nonumber\\ \eta_\unc(w) := \epsilon\left(\sum_{j=1}^L\norm{a_j\nabla w}_D^2\right)^{1/2}. \label{eq:Residuals}
\end{gather}
The quantity $\eta_h$ is computable, whereas $\eta$ involves a supremum over $\V$. Following \cite{CarstensenDemkowiczGopalakrishnan2014,Fuhrer2025Posteriori}, we bound the difference with the help of a linear operator $\Pi_h : \V \to \V_h$ with $\norm{\Pi_hv}_\V \le C_\Pi\norm{v}_\V$ for all $v \in \V$. Denoting by $I$ the identity of $\V$, the complementary residual is
\begin{equation}\label{eq:Mu}
    \mu(\sol{w}) := \norm{(F-B_0\sol{w})\circ(I - \Pi_h)}_{\V^*} = \sup_{v\in\V\setminus\{0\}}\frac{\DP{F-B_0\sol{w},v - \Pi_hv}_{\V^*,\V}}{\norm{v}_\V}.
\end{equation}
The following lemma relates these quantities. We state it for a general functional, since it is also applied to the residuals of the sensitivity problems in \Cref{sec:FEM}. Its first inequality holds because $\V_h \subset \V$, and the second one is \cite[Th.~1]{Fuhrer2025Posteriori}, whose proof applies verbatim to every $\ell \in \V^*$; for a Fortin operator, it reduces to a version of \cite[Th.~2.1]{CarstensenDemkowiczGopalakrishnan2014}.

\begin{lemma}[Residual splitting]\label{lem:Splitting}
    For every $\ell \in \V^*$,
    \begin{equation*}
        \norm{\ell}_{(\V_h)^*} \le \norm{\ell}_{\V^*} \le C_\Pi\norm{\ell}_{(\V_h)^*} + \norm{\ell\circ(I-\Pi_h)}_{\V^*}.
    \end{equation*}
    In particular, $\eta_h(\sol{w}) \le \eta(\sol{w}) \le C_\Pi\eta_h(\sol{w}) + \mu(\sol{w})$ for every $\sol{w} \in \U$.
\end{lemma}

The next theorem is the main a posteriori result. It bounds the root-mean-square error of $\sol{w}$ as an approximation of the random solution $\sol{u}$, and not only of $\sol{u}_0$, by the nominal residual and the uncertainty estimator $\eta_\unc$ of \cite[Prop.~2.7]{GuignardNobilePicasso2016}.

\begin{theorem}[A posteriori bounds]\label{thm:Aposteriori}
    Let \Cref{assum:Coefficient} hold and let $\sol{w}=(w,\hat{\xi})\in\U$ be deterministic. For $j=1,\dots,L$, let $G_j\in\V^*$ be given by $\DP{G_j,v}_{\V^*,\V}:=(a_j\nabla w,\nabla_hv)_D$ for $v\in\V$, and let the uncertainty indicators $\hat{\eta}_{\unc}(w)$ and $\eta_{\unc,h}(w)$ and the quantity $\nu(\sol{w})$ be given by
    \begin{gather*}
        \hat{\eta}_{\unc}(w):=\epsilon\left(\sum_{j=1}^L\norm{G_j}_{\V^*}^2\right)^{1/2}, \qquad \eta_{\unc,h}(w):=\epsilon\left(\sum_{j=1}^L\norm{G_j}_{(\V_h)^*}^2\right)^{1/2},\\
        \nu(\sol{w}):=\left(\norm{F-B_0\sol{w}}_{H^{-1}(D)}^2+ \epsilon^2\sum_{j=1}^L\norm{G_j}_{H^{-1}(D)}^2\right)^{1/2}.
    \end{gather*}
    Then $\eta_{\unc,h}(w)\le\hat{\eta}_{\unc}(w)\le\eta_\unc(w)$, and
    \begin{gather}
        \bigl(\eta_h(\sol{w})^2+\eta_{\unc,h}(w)^2\bigr)^{1/2} \le \bigl(\eta(\sol{w})^2+\hat{\eta}_{\unc}(w)^2\bigr)^{1/2} \le M\,\E\bigl[\norm{\sol{u}-\sol{w}}_\U^2\bigr]^{1/2}, \label{eq:AposterioriLower}\\
        \E\bigl[\norm{\sol{u}-\sol{w}}_\U^2\bigr]^{1/2} \le \frac{1}{\beta}\bigl(\eta(\sol{w})^2+\hat{\eta}_{\unc}(w)^2\bigr)^{1/2} \le \frac{1}{\beta}\bigl(\eta(\sol{w})^2 + \eta_\unc(w)^2\bigr)^{1/2}, \label{eq:AposterioriU}\\
        \frac{\nu(\sol{w})}{a_{\max}} \le \E\bigl[\norm{\nabla(u-w)}_D^2\bigr]^{1/2} \le \frac{\nu(\sol{w})}{a_{\min}} \le \frac{1}{a_{\min}}\bigl((1+C_{\mathtt{P}}^2)\,\eta(\sol{w})^2 + \eta_\unc(w)^2\bigr)^{1/2}. \label{eq:AposterioriH1}
    \end{gather}
\end{theorem}

\begin{proof}
    Let $G$ be given by $\DP{G,v}_{\V^*,\V}:=-((a-a_0)\nabla w,\nabla_hv)_D$ for $v\in\V$. Then $G=-\epsilon\sum_{j=1}^LY_jG_j\in L^2_P(\Omega;\V^*)$. By \eqref{eq:BrokenProblem} and the definition of $b_0$, almost surely,
    \begin{equation}\label{eq:ErrorEquation}
        b(\sol{u}-\sol{w},v)=\DP{F-B_0\sol{w}+G,v}_{\V^*,\V}\qquad\forall v\in\V.
    \end{equation}
    Since $\norm{\nabla_hv}_D\le\norm{v}_\V$, we have $\E[\norm{G}_{\V^*}^2]\le\E[\norm{(a-a_0)\nabla w}_D^2]$, and the right-hand side is $\eta_\unc(w)^2$ because $\E[Y_iY_j]=\delta_{ij}$. Let $X$ be one of the spaces $\V^*$, $(\V_h)^*$ and $H^{-1}(D)$, where a functional in $\V^*$ is restricted to $\V_h$ and to $H_0^1(D)$, respectively, and let $(\,\bullet\,,\,\bullet\,)_X$ be the inner product induced by the Riesz map of $\V$, $\V_h$ and of $H_0^1(D)$ with the norm $\norm{\nabla\,\bullet\,}_D$, so that $\norm{\,\bullet\,}_X$ is the norm of \eqref{eq:Residuals} or \eqref{eq:HminusOne}.

    The functional $F-B_0\sol{w}$ is deterministic. Since $\E[Y_j]=0$, $\E[G]=0$, and the mixed term in the mean square vanishes. Moreover, $\E[Y_iY_j]=\delta_{ij}$ gives $\E[\norm{G}_X^2]=\epsilon^2\sum_{j=1}^L\norm{G_j}_X^2$. Hence, for each of the three choices of $X$,
    \begin{equation}\label{eq:NominalResidualMoment}
        \E\bigl[\norm{F-B_0\sol{w}+G}_X^2\bigr] =\norm{F-B_0\sol{w}}_X^2+\epsilon^2\sum_{j=1}^L\norm{G_j}_X^2.
    \end{equation}
    For $X=\V^*$, $X=(\V_h)^*$ and $X=H^{-1}(D)$, the right-hand side is, respectively, $\eta(\sol{w})^2+\hat{\eta}_\unc(w)^2$, $\eta_h(\sol{w})^2+\eta_{\unc,h}(w)^2$ and $\nu(\sol{w})^2$.

    By \eqref{eq:Continuity}, \eqref{eq:InfSup} and \eqref{eq:ErrorEquation}, the chain $\beta\norm{\sol{u}-\sol{w}}_\U \le\norm{F-B_0\sol{w}+G}_{\V^*} \le M\norm{\sol{u}-\sol{w}}_\U$ holds almost surely. Squaring, taking expectations and using \eqref{eq:NominalResidualMoment} with $X=\V^*$ gives the second inequality in \eqref{eq:AposterioriLower} and the first one in \eqref{eq:AposterioriU}. Since $\V_h\subset\V$, restriction cannot increase the dual norm, so that $\eta_h(\sol{w})\le\eta(\sol{w})$ and $\eta_{\unc,h}(w)\le\hat{\eta}_\unc(w)$. This yields the first inequality in \eqref{eq:AposterioriLower}. By the bound of $\E[\norm{G}_{\V^*}^2]$ above, $\hat{\eta}_\unc(w)\le\eta_\unc(w)$, which gives the second inequality in \eqref{eq:AposterioriU}.

    For $z\in H_0^1(D)$, \Cref{lem:Duality} gives $\DP{F-B_0\sol{w},z}_{\V^*,\V}=(f,z)_D-(a_0\nabla w,\nabla z)_D$ and $b(\sol{u}-\sol{w},z)=(a\nabla(u-w),\nabla z)_D$. The absolute value of the latter is at most $a_{\max}\norm{\nabla(u-w)}_D\norm{\nabla z}_D$. Thus \eqref{eq:HminusOne}, \eqref{eq:StabilityH1} and \eqref{eq:ErrorEquation} imply that, almost surely, $a_{\min}\norm{\nabla(u-w)}_D \le\norm{F-B_0\sol{w}+G}_{H^{-1}(D)} \le a_{\max}\norm{\nabla(u-w)}_D$. Equation \eqref{eq:NominalResidualMoment} with $X=H^{-1}(D)$ now gives the first two inequalities in \eqref{eq:AposterioriH1}. Finally, \eqref{eq:HminusOne} and $\norm{G_j}_{H^{-1}(D)}\le\norm{a_j\nabla w}_D$ give $\nu(\sol{w})^2\le(1+C_{\mathtt{P}}^2)\eta(\sol{w})^2+\eta_\unc(w)^2$, which proves the last inequality in \eqref{eq:AposterioriH1}.
\end{proof}

\Cref{thm:Aposteriori} is the counterpart of \cite[Prop.~2.7]{GuignardNobilePicasso2016}, where the spatial part of the estimator is a residual estimator with unknown interpolation constants and the bound has an additional factor $\sqrt{2}$. Here, the spatial part is the dual norm $\eta(\sol{w})$, and the factor $\sqrt{2}$ is avoided because the perturbation term $G$ has zero mean and is therefore orthogonal to the deterministic residual in $L^2_P(\Omega;\V^*)$. Moreover, \eqref{eq:AposterioriLower} and \eqref{eq:AposterioriU} show that $\eta(\sol{w})^2+\hat{\eta}_\unc(w)^2$ is equivalent to the mean-square error, so that both the spatial and the uncertainty part are efficient. The first step of the proof, namely the equivalence between the error in $L^2_P(\Omega;\U)$ and the residual in $L^2_P(\Omega;\V^*)$, is an instance of the relation between errors and residuals of parameter-dependent problems on which the residual loss functions of \cite{BachmayrDahmenOster2026} are based. In contrast, the identity \eqref{eq:NominalResidualMoment}, which separates the nominal and the uncertainty part of the residual, relies on the affine dependence of $a$ on $Y_1,\dots,Y_L$ and on their first two moments. Finally, by \Cref{lem:Splitting}, the bounds \eqref{eq:AposterioriU} and \eqref{eq:AposterioriH1} hold with $\eta(\sol{w})$ replaced by $C_\Pi\eta_h(\sol{w}) + \mu(\sol{w})$.

The last bounds in \eqref{eq:AposterioriU} and \eqref{eq:AposterioriH1} involve $\eta_\unc(w)$, which only requires integrals of $a_j\nabla w$, whereas the lower bound \eqref{eq:AposterioriLower} involves the dual norms in $\hat{\eta}_\unc(w)$ and $\eta_{\unc,h}(w)$. According to the next corollary, these three quantities are equivalent up to an oscillation of the coefficients $a_1,\dots,a_L$, so that $\eta_\unc$ is also efficient. For $j = 1,\dots,L$, let $\bar{a}_j$ be given by $\bar{a}_j|_T := |T|^{-1}\int_Ta_j\dx$ for $T\in\T_h$, and let
\begin{equation}\label{eq:OscUnc}
    \osc_\unc(w) := \epsilon\left(\sum_{j=1}^L\norm{(a_j - \bar{a}_j)\nabla w}_D^2\right)^{1/2} \qquad\text{and}\qquad \kappa_h := \bigl(1 + h^2/\pi^2\bigr)^{1/2}.
\end{equation}

\begin{corollary}[Equivalence of the uncertainty indicators]\label{cor:EquivalenceUnc}
    Under the assumptions of \Cref{thm:Aposteriori}, let $\osc_\unc(w)$ and $\kappa_h$ be given by \eqref{eq:OscUnc}. Then
    \begin{equation}\label{eq:UncEquivalence}
        \hat{\eta}_\unc(w)^2 \le \eta_\unc(w)^2 \le \kappa_h^2\,\hat{\eta}_\unc(w)^2 + \osc_\unc(w)^2.
    \end{equation}
    If, in addition, $w \in \mathcal{P}_k(\T_h)$ and $\mathcal{P}_k(\T_h) \subset \V_h$ for some integer $k \ge 1$, then \eqref{eq:UncEquivalence} also holds with $\eta_{\unc,h}(w)$ in place of $\hat{\eta}_\unc(w)$.
\end{corollary}

\begin{proof}
    Let $j \in \{1,\dots,L\}$ and let $G_j \in \V^*$ be as in \Cref{thm:Aposteriori}. The space $\nabla_h\V$ is closed in $L^2(D)^d$, and we denote by $g_j$ the orthogonal projection of $a_j\nabla w$ onto it. Let $v_j \in \V$ have zero mean on each element and satisfy $\nabla_hv_j = g_j$. Since each $T \in \T_h$ is convex, $\norm{v_j}_T \le (h_T/\pi)\norm{\nabla v_j}_T$ \cite{PayneWeinberger1960,Bebendorf2003}, so that $\norm{v_j}_\V \le \kappa_h\norm{g_j}_D$ and $\norm{g_j}_D^2 = (a_j\nabla w,\nabla_hv_j)_D = \DP{G_j,v_j}_{\V^*,\V} \le \kappa_h\norm{G_j}_{\V^*}\norm{g_j}_D$. Moreover, $\norm{a_j\nabla w - g_j}_D \le \norm{(a_j-\bar{a}_j)\nabla w}_D$, since $\bar{a}_j\nabla w = \nabla_h(\bar{a}_jw)$ belongs to $\nabla_h\V$. Therefore, the Pythagorean theorem gives $\norm{a_j\nabla w}_D^2 \le \kappa_h^2\norm{G_j}_{\V^*}^2 + \norm{(a_j-\bar{a}_j)\nabla w}_D^2$, and multiplying by $\epsilon^2$ and summing over $j$ gives the second inequality in \eqref{eq:UncEquivalence}. Under the additional assumption, the same argument with $\nabla_h\V$ replaced by $\nabla_h\mathcal{P}_k(\T_h)$ gives $v_j \in \V_h$ and the same bound with $\norm{G_j}_{(\V_h)^*}$ in place of $\norm{G_j}_{\V^*}$. The first inequality in \eqref{eq:UncEquivalence} and its analogue for $\eta_{\unc,h}(w)$ are stated in \Cref{thm:Aposteriori}.
\end{proof}

Since $\kappa_h \ge 1$, adding $\eta(\sol{w})^2$ to \eqref{eq:UncEquivalence} and using \eqref{eq:AposterioriLower} gives
\begin{equation}\label{eq:UncEfficiency}
    \eta(\sol{w})^2 + \eta_\unc(w)^2 \le \kappa_h^2M^2\,\E\bigl[\norm{\sol{u}-\sol{w}}_\U^2\bigr] + \osc_\unc(w)^2.
\end{equation}
Hence, by \eqref{eq:AposterioriU}, the quantity $(\eta(\sol{w})^2 + \eta_\unc(w)^2)^{1/2}$ bounds the error in the norm of $\U$ from above and, up to $\osc_\unc(w)$, from below, for every $\sol{w} \in \U$. The oscillation vanishes if $a_1,\dots,a_L$ are constant on each element. If $a_j|_T \in W^{1,\infty}(T)$ for all $T \in \T_h$ and $j = 1,\dots,L$, then $a_j$ is Lipschitz continuous and attains its mean value on the convex element $T$, so that $\osc_\unc(w) \le \epsilon h\bigl(\sum_{j=1}^L\max_{T\in\T_h}\norm{\nabla a_j}_{L^\infty(T)}^2\bigr)^{1/2}\norm{\nabla w}_D$, which is of order $\epsilon h$ if $\norm{\nabla w}_D$ is bounded. For conforming finite elements and the error of the gradient, the proof of a lower bound for $\eta_\unc$ is reported as missing in \cite[Rem.~1.3.8]{Guignard2016Posteriori}, whereas a conforming counterpart of $\eta_{\unc,h}$ satisfies two-sided bounds up to the spatial estimator and higher-order terms \cite[Prop.~1.B.1]{Guignard2016Posteriori}; \eqref{eq:UncEfficiency} bounds $\eta_\unc(w)$, up to $\osc_\unc(w)$, by the error in the norm of $\U$, which also measures the flux.

The argument of \Cref{thm:Aposteriori} also applies to first-order approximations. Let $\sol{w}^1 := \sol{w}_0 + \epsilon\sum_{j=1}^LY_j\sol{W}_j$ with deterministic $\sol{w}_0 = (w_0,\hat{\xi}_0)$ and $\sol{W}_j = (W_j,\hat{\Xi}_j)$ in $\U$, as for instance the approximations \eqref{eq:FirstOrder} below. Moreover, let $\mathcal{H}_0 := F - B_0\sol{w}_0$ and, for $1 \le i,j \le L$, let $\mathcal{H}_j$ and $\mathcal{Q}_{ij}$ in $\V^*$ be given, for $v \in \V$, by
\begin{equation*}
    \DP{\mathcal{H}_j,v}_{\V^*,\V} := -(a_j\nabla w_0,\nabla_hv)_D - b_0(\sol{W}_j,v) \quad\text{and}\quad \DP{\mathcal{Q}_{ij},v}_{\V^*,\V} := (a_i\nabla W_j,\nabla_hv)_D.
\end{equation*}
The sensitivity residuals and the estimator of the second-order term are
\begin{equation}\label{eq:EtaFirst}
    \eta_j(\sol{w}^1) := \norm{\mathcal{H}_j}_{\V^*} \quad\text{and}\quad \eta_{\mathrm{rem}}(\sol{w}^1) := \epsilon^2\,\E\left[\left\|\sum_{i,j=1}^LY_iY_ja_i\nabla W_j\right\|_D^2\right]^{1/2}.
\end{equation}
The load of $\eta_j$ involves $w_0$ and not $u_0$, as the load of the discrete sensitivity problems defined after \eqref{eq:MixedFEM} below. Moreover, $\eta_{\mathrm{rem}}$ is computable from the moments of order four of $(Y_j)_j$, and, as in \eqref{eq:RemainderLoad}, $\eta_{\mathrm{rem}}(\sol{w}^1) \le \epsilon^2S_L\sum_{j=1}^L\norm{Y_j}_{L^\infty_P(\Omega)}\norm{\nabla W_j}_D$.

\begin{theorem}[A posteriori bounds for first-order approximations]\label{thm:AposterioriFirst}
    Let \Cref{assum:Coefficient} hold, let $\sol{w}^1$ be as above and let $\eta_j$ and $\eta_{\mathrm{rem}}$ be given by \eqref{eq:EtaFirst}. Set $\eta^1(\sol{w}^1):=(\eta(\sol{w}_0)^2+\epsilon^2 \sum_{j=1}^L\eta_j(\sol{w}^1)^2)^{1/2}$. Let $\ell\in L^2_P(\Omega;\V^*)$ be given by $\DP{\ell,v}_{\V^*,\V}:=(f,v)_D-b(\sol{w}^1,v)$ for $v\in\V$. For $X\in\{\V^*,(\V_h)^*,H^{-1}(D)\}$ as in the proof of \Cref{thm:Aposteriori}, set $\vartheta_X(\sol{w}^1):=\E[\norm{\ell}_X^2]^{1/2}$. Then, with $t_+:=\max\{t,0\}$,
    \begin{gather}
        \bigl(\eta^1(\sol{w}^1)-\eta_{\mathrm{rem}}(\sol{w}^1)\bigr)_+ \le \vartheta_{\V^*}(\sol{w}^1) \le M\,\E\bigl[\norm{\sol{u}-\sol{w}^1}_\U^2\bigr]^{1/2}, \label{eq:AposterioriFirstLower}\\
        \E\bigl[\norm{\sol{u}-\sol{w}^1}_\U^2\bigr]^{1/2} \le \frac{1}{\beta}\vartheta_{\V^*}(\sol{w}^1) \le \frac{1}{\beta}\bigl(\eta^1(\sol{w}^1) + \eta_{\mathrm{rem}}(\sol{w}^1)\bigr), \label{eq:AposterioriFirstU}\\
        \begin{aligned}
            &\frac{1}{a_{\max}}\vartheta_{H^{-1}(D)}(\sol{w}^1) \le \E\bigl[\norm{\nabla(u-w^1)}_D^2\bigr]^{1/2} \le \frac{1}{a_{\min}}\vartheta_{H^{-1}(D)}(\sol{w}^1)\\
            &\qquad\le \frac{1}{a_{\min}}\bigl((1+C_{\mathtt{P}}^2)^{1/2}\eta^1(\sol{w}^1) + \eta_{\mathrm{rem}}(\sol{w}^1)\bigr).
        \end{aligned} \label{eq:AposterioriFirstH1}
    \end{gather}

    For each of the three choices of $X$,
    \begin{equation}\label{eq:FirstResidualMoments}
        \begin{aligned}
            \vartheta_X(\sol{w}^1)^2 &=\norm{\mathcal{H}_0}_X^2+\epsilon^2\sum_{j=1}^L\norm{\mathcal{H}_j}_X^2 -2\epsilon^2\sum_{j=1}^L(\mathcal{H}_0,\mathcal{Q}_{jj})_X\\
            &\quad-2\epsilon^3\sum_{i,j,k=1}^L\E[Y_iY_jY_k]\, (\mathcal{H}_i,\mathcal{Q}_{jk})_X\\
            &\quad+\epsilon^4\sum_{i,j,k,l=1}^L\E[Y_iY_jY_kY_l]\, (\mathcal{Q}_{ij},\mathcal{Q}_{kl})_X.
        \end{aligned}
    \end{equation}
    In particular, $\vartheta_{(\V_h)^*}(\sol{w}^1) \le M\,\E[\norm{\sol{u}-\sol{w}^1}_\U^2]^{1/2}$.
\end{theorem}

\begin{proof}
    By \eqref{eq:BrokenProblem}, $\DP{\ell,v}_{\V^*,\V}=b(\sol{u}-\sol{w}^1,v)$ for all $v\in\V$, and expanding $a=a_0+\epsilon\sum_{i}Y_ia_i$ and $\sol{w}^1$ in $b(\sol{w}^1,v)$ gives, almost surely,
    \begin{equation}\label{eq:ErrorEquationFirst}
        \ell=\mathcal{H}_0+\epsilon\sum_{j=1}^LY_j\mathcal{H}_j -\epsilon^2\sum_{i,j=1}^LY_iY_j\mathcal{Q}_{ij}.
    \end{equation}
    By \eqref{eq:Continuity} and \eqref{eq:InfSup}, $\beta\norm{\sol{u}-\sol{w}^1}_\U\le\norm{\ell}_{\V^*} \le M\norm{\sol{u}-\sol{w}^1}_\U$. For $z\in H_0^1(D)$, \Cref{lem:Duality} gives $\DP{\ell,z}_{\V^*,\V}=(a\nabla(u-w^1),\nabla z)_D$. Thus \eqref{eq:HminusOne}, \eqref{eq:StabilityH1} and the coefficient bound give $a_{\min}\norm{\nabla(u-w^1)}_D\le\norm{\ell}_{H^{-1}(D)} \le a_{\max}\norm{\nabla(u-w^1)}_D$. Squaring, taking expectations and then taking square roots proves the second inequality in \eqref{eq:AposterioriFirstLower}, the first one in \eqref{eq:AposterioriFirstU} and the first two in \eqref{eq:AposterioriFirstH1}.

    By \eqref{eq:Residuals} and \eqref{eq:EtaFirst}, $\norm{\mathcal{H}_0}_{\V^*}=\eta(\sol{w}_0)$ and $\norm{\mathcal{H}_j}_{\V^*}=\eta_j(\sol{w}^1)$ for $1\le j\le L$. As in \eqref{eq:NominalResidualMoment}, centering and orthonormality show that the mean square of the $X$-norm of $\mathcal{H}_0+\epsilon\sum_jY_j\mathcal{H}_j$ is $\norm{\mathcal{H}_0}_X^2+\epsilon^2\sum_j\norm{\mathcal{H}_j}_X^2$. The square root of this expression is $\eta^1(\sol{w}^1)$ for $X=\V^*$ and is at most $(1+C_{\mathtt{P}}^2)^{1/2}\eta^1(\sol{w}^1)$ for $X=H^{-1}(D)$ by \eqref{eq:HminusOne}. For either choice of $X$, the Cauchy--Schwarz inequality shows that $\norm{\sum_{i,j}Y_iY_j\mathcal{Q}_{ij}}_X \le \norm{\sum_{i,j}Y_iY_ja_i\nabla W_j}_D$. The quadratic term therefore has norm at most $\eta_{\mathrm{rem}}(\sol{w}^1)$ in $L^2_P(\Omega;X)$. Applying the triangle inequality to \eqref{eq:ErrorEquationFirst} proves the last inequalities in \eqref{eq:AposterioriFirstU} and \eqref{eq:AposterioriFirstH1}. The reverse triangle inequality in $L^2_P(\Omega;\V^*)$ gives $\eta^1(\sol{w}^1)-\eta_{\mathrm{rem}}(\sol{w}^1)\le\vartheta_{\V^*}(\sol{w}^1)$. Since $\vartheta_{\V^*}(\sol{w}^1)\ge0$, this proves the first inequality in \eqref{eq:AposterioriFirstLower}.

    To obtain \eqref{eq:FirstResidualMoments}, we expand the squared $X$-norm of the right-hand side of \eqref{eq:ErrorEquationFirst} and take expectations. The square of the first two terms is computed above. Since $\E[Y_iY_j]=\delta_{ij}$, the mixed product of $\mathcal{H}_0$ and the quadratic term contributes $-2\epsilon^2\sum_{j=1}^L(\mathcal{H}_0,\mathcal{Q}_{jj})_X$. Finally, the mixed product of $\epsilon\sum_jY_j\mathcal{H}_j$ and the quadratic term and the square of the latter contribute the last two terms of \eqref{eq:FirstResidualMoments}. Centering alone does not eliminate the third moments. The dual inner products for $X=(\V_h)^*$ are computed by solving the finite-dimensional Riesz problems on $\V_h$. Restriction gives $\vartheta_{(\V_h)^*}(\sol{w}^1) \le\vartheta_{\V^*}(\sol{w}^1)$, so \eqref{eq:AposterioriFirstLower} proves the discrete lower bound.
\end{proof}

Since $\eta_{\mathrm{rem}}(\sol{w}^1) = \O(\epsilon^2)$, the last bounds in \eqref{eq:AposterioriFirstU} and \eqref{eq:AposterioriFirstH1} consist of the spatial residuals and a term of order $\epsilon^2$, as the a priori estimate \eqref{eq:APrioriFirst} below. The $\V^*$ and $H^{-1}(D)$ norms in \Cref{thm:Aposteriori,thm:AposterioriFirst} are not computable in general, whereas the discrete $(\V_h)^*$ norms are; in \Cref{sec:FEM,sec:NN} we bound the former for finite element and neural network approximations, respectively.

\section{Finite element approximation}\label{sec:FEM}

In this section the trial class is a finite element subspace of $\U$. For $m \ge 0$, let $\RT_m(\T_h) \subset H(\div,D)$ be the Raviart--Thomas space of order $m$ \cite{BoffiBrezziFortin2013}. Given integers $k \ge 1$ and $\Delta k \ge d-1$, we consider
\begin{equation}\label{eq:FEMSpaces}
    \U_h := \bigl(\mathcal{P}_k(\T_h)\cap H_0^1(D)\bigr)\times\gamma_n\bigl(\RT_{k-1}(\T_h)\bigr) \subset \U, \qquad \V_h := \mathcal{P}_{k+\Delta k}(\T_h) \subset \V.
\end{equation}
The discrete nominal solution $\sol{u}_{0,h} \in \U_h$ minimizes $\eta_h$ over $\U_h$, where $\eta_h$ is given by \eqref{eq:Residuals} with this choice of $\V_h$. Since the norm of $\V$ is induced by an inner product, $\sol{u}_{0,h}$ is characterized by the mixed problem \cite[Sect.~2.3]{CohenDahmenWelper2012} (see also \cite[Ths.~6.1 and 6.3]{DemkowiczGopalakrishnan2025}): find $(r_h,\sol{u}_{0,h}) \in \V_h\times\U_h$ such that
\begin{equation}\label{eq:MixedFEM}
    \begin{aligned}
        (r_h,v_h)_\V + b_0(\sol{u}_{0,h},v_h) &= (f,v_h)_D && \forall v_h\in\V_h,\\
        b_0(\sol{w}_h,r_h) &= 0 && \forall\sol{w}_h\in\U_h,
    \end{aligned}
\end{equation}
and $\eta_h(\sol{u}_{0,h}) = \norm{r_h}_\V$. Because $\V_h$ is a broken space, the Gram matrix of $(\,\bullet\,,\,\bullet\,)_\V$ in $\V_h$ is block diagonal. The discrete sensitivities $\sol{U}_{j,h} \in \U_h$ and the corresponding residuals $r_{j,h} \in \V_h$ are defined in the same way, with $(f,v_h)_D$ replaced by $-(a_j\nabla u_{0,h},\nabla_h v_h)_D$, so that \eqref{eq:MixedFEM} is solved $L+1$ times with the same matrix. Finally, the discrete first-order approximation is
\begin{equation}\label{eq:FirstOrder}
    \sol{u}_h^1(\omega) := \sol{u}_{0,h} + \epsilon\sum_{j=1}^L\sol{U}_{j,h}Y_j(\omega).
\end{equation}

The analysis of these problems relies on the operator constructed in \cite{Demkowicz2013Primal,GopalakrishnanQiu2014}, which is a Fortin operator for $b_0$ if $a_0$ is constant on each element. For a general $a_0$, its defect is measured by the deviation of $a_0$ from its element-wise mean. Let $\bar{a}_0$ be given by $\bar{a}_0|_T := |T|^{-1}\int_Ta_0\dx$ for $T\in\T_h$, let $\bar{b}_0$ be the form $b$ with $\bar{a}_0$ in place of $a$, and let
\begin{equation}\label{eq:CoefficientOsc}
    \osc_a(\sol{w}) := \norm{(a_0 - \bar{a}_0)\nabla w}_D \qquad\text{for } \sol{w} = (w,\hat{\xi})\in\U.
\end{equation}
The next lemma recalls this operator and quantifies its defect. We set $\mathcal{P}_{-1}(T) := \{0\}$.

\begin{lemma}[Fortin operator]\label{lem:Fortin}
    There is a linear operator $\Pi_{\mathrm{F}} : \V \to \V_h$ such that, for all $T \in \T_h$ and $v \in \V$, $(v - \Pi_{\mathrm{F}}v, p)_T = 0$ for all $p \in \mathcal{P}_{k-2}(T)$, $\int_\Gamma(v - \Pi_{\mathrm{F}}v)p_\Gamma\,\mathrm{d}s = 0$ for every face $\Gamma$ of $T$ and all $p_\Gamma \in \mathcal{P}_{k-1}(\Gamma)$, and $\norm{\Pi_{\mathrm{F}}v}_{\V(T)} \le C_{\mathtt{F}}\norm{v}_{\V(T)}$, with $C_{\mathtt{F}}$ depending only on $d$, $k$, the shape regularity of $\T_h$ and $\operatorname{diam}(D)$. Moreover, with $\osc_a$ given by \eqref{eq:CoefficientOsc}, for all $\sol{w}_h = (w_h,\hat{\xi}_h) \in \U_h$ and $v \in \V$,
    \begin{equation}\label{eq:FortinDefect}
        \DP{\hat{\xi}_h, v - \Pi_{\mathrm{F}}v}_{\partial\T_h} = 0 \qquad\text{and}\qquad |b_0(\sol{w}_h, v - \Pi_{\mathrm{F}}v)| \le (1+C_{\mathtt{F}})\osc_a(\sol{w}_h)\norm{v}_\V.
    \end{equation}
\end{lemma}

\begin{proof}
    The existence of a local operator with the stated moment conditions and bound, with values in $\mathcal{P}_{k-1+d}(T) \subset \mathcal{P}_{k+\Delta k}(T)$, is \cite[Lem.~3.2]{GopalakrishnanQiu2014}, as recalled in the proof of \cite[Th.~4.1]{Demkowicz2013Primal}. In the proof of \cite[Lem.~3.2]{GopalakrishnanQiu2014}, the bound of $\norm{\Pi_{\mathrm{F}}v}_T$ contains the term $h_T\norm{\nabla v}_T$, so that $C_{\mathtt{F}}$ also depends on an upper bound of $h_T$, for which we take $\operatorname{diam}(D)$. Let $\sol{w}_h = (w_h,\gamma_n q_h) \in \U_h$ and $z := v - \Pi_{\mathrm{F}}v$. On each element, $\bar{a}_0\Delta w_h \in \mathcal{P}_{k-2}(T)$, and $\bar{a}_0\nabla w_h\cdot n_T$ and $q_h\cdot n_T$ belong to $\mathcal{P}_{k-1}(\Gamma)$ on each face $\Gamma$. Hence, \eqref{eq:TraceOperator} and the face moments of $z$ give the identity in \eqref{eq:FortinDefect}, and integration by parts and all the moments give $(\bar{a}_0\nabla w_h,\nabla_h z)_D = 0$, so that $\bar{b}_0(\sol{w}_h,z) = 0$. Finally, $b_0(\sol{w}_h,z) = \bar{b}_0(\sol{w}_h,z) + ((a_0-\bar{a}_0)\nabla w_h,\nabla_hz)_D$, and the inequality in \eqref{eq:FortinDefect} follows from $\norm{\nabla_hz}_D \le \norm{z}_\V \le (1+C_{\mathtt{F}})\norm{v}_\V$.
\end{proof}

Although $\Pi_{\mathrm{F}}$ is not a Fortin operator for $b_0$ for a general $a_0$, the discrete inf-sup condition holds for every $a_0$ that satisfies \Cref{assum:Coefficient}, with a constant that depends on the mesh only through $C_{\mathtt{F}}$. In the proof, which is a discrete counterpart of that of \cite[Th.~3.3]{CarstensenDemkowiczGopalakrishnan2016}, the first component is controlled by testing with itself, and the flux by the identity in \eqref{eq:FortinDefect}, which involves only the interface term.

\begin{lemma}[Discrete stability]\label{lem:DiscreteInfSup}
    Let \Cref{assum:Coefficient} hold, let $C_{\mathtt{F}}$ be the constant of \Cref{lem:Fortin}, and let
    \begin{equation*}
        c_{\mathtt{a},0} := a_{0,\min}(1+C_{\mathtt{P}}^2)^{-1/2} \qquad\text{and}\qquad \beta_{0,h} := \bigl(c_{\mathtt{a},0}^{-2} + C_{\mathtt{F}}^2(a_{0,\max}/c_{\mathtt{a},0}+1)^2\bigr)^{-1/2}.
    \end{equation*}
    Then
    \begin{equation}\label{eq:DiscreteInfSup}
        \beta_{0,h}\norm{\sol{w}_h}_\U \le \sup_{v_h\in\V_h\setminus\{0\}}\frac{b_0(\sol{w}_h,v_h)}{\norm{v_h}_\V} \qquad \forall\sol{w}_h\in\U_h.
    \end{equation}
    Moreover, $\beta_{0,h} \ge \beta_0/\max\{1,C_{\mathtt{F}}\}$.
\end{lemma}

\begin{proof}
    Let $\sol{w}_h = (w_h,\hat{\xi}_h) \in\U_h$. We denote by $B_h : \U_h \to (\V_h)^*$ the operator given by $\DP{B_h\sol{x}_h,v_h}_{(\V_h)^*,\V_h} := b_0(\sol{x}_h,v_h)$, so that the supremum in \eqref{eq:DiscreteInfSup} is $\norm{B_h\sol{w}_h}_{(\V_h)^*}$. Since $w_h \in H_0^1(D)$, the second statement of \Cref{lem:Duality} gives $\DP{\hat{\xi}_h,w_h}_{\partial\T_h} = 0$. Moreover, $w_h \in \V_h$, because $\mathcal{P}_k(\T_h) \subset \V_h$. Hence, we have $a_{0,\min}\norm{\nabla w_h}_D^2 \le (a_0\nabla w_h,\nabla w_h)_D = b_0(\sol{w}_h,w_h) \le \norm{B_h\sol{w}_h}_{(\V_h)^*}\norm{w_h}_\V$. Together with $\norm{w_h}_\V \le (1+C_{\mathtt{P}}^2)^{1/2}\norm{\nabla w_h}_D$, this gives $c_{\mathtt{a},0}\norm{\nabla w_h}_D \le \norm{B_h\sol{w}_h}_{(\V_h)^*}$. For the flux, let $v \in \V$. By the identity in \eqref{eq:FortinDefect}, the definition of $b_0$ and $\Pi_{\mathrm{F}}v \in \V_h$,
    \begin{equation*}
        \begin{aligned}
            \DP{\hat{\xi}_h,v}_{\partial\T_h} = \DP{\hat{\xi}_h,\Pi_{\mathrm{F}}v}_{\partial\T_h} &= (a_0\nabla w_h,\nabla_h\Pi_{\mathrm{F}}v)_D - b_0(\sol{w}_h,\Pi_{\mathrm{F}}v)\\
            &\le \bigl(a_{0,\max}\norm{\nabla w_h}_D + \norm{B_h\sol{w}_h}_{(\V_h)^*}\bigr)\norm{\Pi_{\mathrm{F}}v}_\V\\
            &\le C_{\mathtt{F}}(a_{0,\max}/c_{\mathtt{a},0}+1)\norm{B_h\sol{w}_h}_{(\V_h)^*}\norm{v}_\V,
        \end{aligned}
    \end{equation*}
    where the last step follows from the bound of $\norm{\nabla w_h}_D$ and from the local bounds of \Cref{lem:Fortin}, which give $\norm{\Pi_{\mathrm{F}}v}_\V \le C_{\mathtt{F}}\norm{v}_\V$. Hence, by the first statement of \Cref{lem:Duality}, $\nsk{\hat{\xi}_h}$ is at most the factor of $\norm{v}_\V$ in the last line, and \eqref{eq:DiscreteInfSup} follows by adding the squares of the two bounds. Finally, by \Cref{thm:WellPosedness} for $b_0$, the constant $\beta_0$ is given by the formula that defines $\beta_{0,h}$ with $C_{\mathtt{F}}$ replaced by $1$. Hence, \mbox{$\beta_{0,h}^{-2} \le \max\{1,C_{\mathtt{F}}^2\}\beta_0^{-2}$}.
\end{proof}

With \Cref{lem:DiscreteInfSup}, the quasi-optimality of the nominal approximation follows from Babu\v{s}ka's theorem, as in the proof of \cite[Th.~2.1]{GopalakrishnanQiu2014}, where a Fortin operator is used only to obtain the discrete inf-sup condition. Besides the quasi-optimality, we need the stability of \eqref{eq:MixedFEM} with respect to a general load, since the loads of the discrete sensitivity problems differ from those of the exact ones.

\begin{theorem}[Quasi-optimality and discrete stability]\label{thm:CDG}
    Let \Cref{assum:Coefficient} hold, let $\beta_{0,h}$ be the constant of \Cref{lem:DiscreteInfSup}, and let $\ell \in \V^*$. Then the problem \eqref{eq:MixedFEM} with $(f,v_h)_D$ replaced by $\DP{\ell,v_h}_{\V^*,\V}$ has a unique solution $(r_h,\sol{w}_h) \in \V_h\times\U_h$, and $\beta_{0,h}\norm{\sol{w}_h}_\U \le \norm{\ell}_{(\V_h)^*}$. Moreover, if $\sol{w} \in \U$ satisfies $b_0(\sol{w},v) = \DP{\ell,v}_{\V^*,\V}$ for all $v \in \V$, then
    \begin{equation*}
        \norm{\sol{w} - \sol{w}_h}_\U \le C_{\mathtt{Q}}\inf_{\sol{x}_h\in\U_h}\norm{\sol{w} - \sol{x}_h}_\U, \qquad C_{\mathtt{Q}} := \frac{M_0}{\beta_{0,h}}.
    \end{equation*}

\end{theorem}

\begin{proof}
    Let $B_h$ be as in the proof of \Cref{lem:DiscreteInfSup}, and let $\mathcal{J}_h : (\V_h)^* \to \V_h$ be the Riesz map. The first equation of the problem gives $r_h = \mathcal{J}_h(\ell - B_h\sol{w}_h)$, where $\ell$ is restricted to $\V_h$, and the second one states that $(r_h,\mathcal{J}_hB_h\sol{x}_h)_\V = 0$ for all $\sol{x}_h \in \U_h$. Hence, by the Pythagorean theorem in $\V_h$, $\norm{\mathcal{J}_h\ell}_\V^2 = \norm{r_h}_\V^2 + \norm{\mathcal{J}_hB_h\sol{w}_h}_\V^2$. Since $\mathcal{J}_h$ is an isometry, we obtain $\norm{\ell}_{(\V_h)^*} \ge \norm{B_h\sol{w}_h}_{(\V_h)^*}$, and \eqref{eq:DiscreteInfSup} gives the stability bound. If $\ell = 0$, it gives $\sol{w}_h = 0$ and then $r_h = 0$; since the problem is a square linear system, it is uniquely solvable. For the quasi-optimality, the two equations of the problem show that $b_0(\sol{w}_h,v_h) = \DP{\ell,v_h}_{\V^*,\V}$ for all $v_h$ in $\mathcal{J}_hB_h(\U_h)$, a space that has the dimension of $\U_h$ because $B_h$ is injective by \eqref{eq:DiscreteInfSup}. Moreover, for $\sol{w}_h \in \U_h$, the supremum in \eqref{eq:DiscreteInfSup} equals $\norm{\mathcal{J}_hB_h\sol{w}_h}_\V$ and is attained at $v_h = \mathcal{J}_hB_h\sol{w}_h$, so that \eqref{eq:DiscreteInfSup} also holds with the supremum taken over $\mathcal{J}_hB_h(\U_h)$. Therefore, Babu\v{s}ka's theorem \cite[Th.~1.1]{DemkowiczGopalakrishnan2025}, with \Cref{thm:WellPosedness} and \eqref{eq:Continuity} for $b_0$, gives the quasi-optimality.
\end{proof}

We now combine the results of \Cref{sec:Generic} with \Cref{thm:CDG}. The following standard interpolation estimates bound the best approximation error in $\U_h$.

\begin{lemma}[Best approximation]\label{lem:BestApproximation}
    Let $s \in \{1,\dots,k\}$, and let $\sol{z} = (z,\gamma_n\sigma) \in \U$ with $z \in H^{s+1}(D)$, $\sigma \in H^s(D)^d$ and $\div\sigma \in H^s(D)$. Then there is $C_{\mathtt{I}} > 0$, depending only on $d$, $k$ and the shape regularity of $\T_h$, such that
    \begin{equation*}
        \inf_{\sol{w}_h\in\U_h}\norm{\sol{z} - \sol{w}_h}_\U \le C_{\mathtt{I}}h^s\Lambda_s(\sol{z}), \qquad \Lambda_s(\sol{z}) := |z|_{H^{s+1}(D)} + |\sigma|_{H^s(D)} + |\div\sigma|_{H^s(D)}.
    \end{equation*}
\end{lemma}

\begin{proof}
    We choose $w_h$ as the Lagrange interpolant of $z$ and $\hat{\xi}_h := \gamma_n(\mathcal{I}_h\sigma)$, with $\mathcal{I}_h$ the canonical interpolant onto $\RT_{k-1}(\T_h)$. By the definition of the flux norm, $\nsk{\gamma_n\sigma - \hat{\xi}_h} \le \norm{\sigma - \mathcal{I}_h\sigma}_{H(\div,D)}$, and the result follows from \cite[Cor.~19.8 and Cor.~19.10]{ErnGuermond2021}.
\end{proof}

Below, $\Lambda_s(\sol{u}_0)$ is taken with $\sigma = a_0\nabla u_0$ and $\div\sigma = -f$, and $\Lambda_s(\sol{U}_j)$ with $\sigma = a_0\nabla U_j + a_j\nabla u_0$ and $\div\sigma = 0$. The following theorem gives a priori estimates for the zeroth- and first-order approximations of the random solution.

\begin{theorem}[A priori estimates]\label{thm:APriori}
    Let \Cref{assum:Coefficient} hold, and assume that $\sol{u}_0$ satisfies the assumptions of \Cref{lem:BestApproximation} for some $s \in \{1,\dots,k\}$. Then
    \begin{align}
        \E\bigl[\norm{\sol{u}-\sol{u}_{0,h}}_\U^2\bigr]^{1/2} &\le C_{\mathtt{Q}}C_{\mathtt{I}}h^s\Lambda_s(\sol{u}_0) + \epsilon\frac{S_LC_{\mathtt{P}}\norm{f}_D}{\beta_0a_{\min}}, \label{eq:APrioriZero}\\
        \norm{\E[\sol{u}] - \sol{u}_{0,h}}_\U &\le C_{\mathtt{Q}}C_{\mathtt{I}}h^s\Lambda_s(\sol{u}_0) + C_{\mathtt{R}}\epsilon^2, \label{eq:APrioriMean}
    \end{align}
    where $C_{\mathtt{R}}$ is the constant of \Cref{lem:Remainder}. If, in addition, $\sol{U}_1,\dots,\sol{U}_L$ satisfy the assumptions of \Cref{lem:BestApproximation} for the same $s$, then
    \begin{equation}\label{eq:APrioriFirst}
        \E\bigl[\norm{\sol{u}-\sol{u}_h^1}_\U^2\bigr]^{1/2} \le C_{\mathtt{Q}}C_{\mathtt{I}}h^s\bigl(\Lambda_s(\sol{u}_0) + \epsilon\Lambda^1_s\bigr) + C_{\mathtt{R}}\epsilon^2,
    \end{equation}
    where $\Lambda^1_s := \bigl(\sum_{j=1}^L(\Lambda_s(\sol{U}_j) + \norm{a_j}_{L^\infty(D)}\Lambda_s(\sol{u}_0)/\beta_{0,h})^2\bigr)^{1/2}$.
\end{theorem}

\begin{proof}
    By \Cref{thm:CDG} and \Cref{lem:BestApproximation}, $\norm{\sol{u}_0 - \sol{u}_{0,h}}_\U \le C_{\mathtt{Q}}C_{\mathtt{I}}h^s\Lambda_s(\sol{u}_0)$. Moreover, $\norm{a - a_0}_{L^\infty(D)} \le \epsilon S_L$ almost surely, so that \eqref{eq:ContinuousDependence} with $a' = a_0$ and $a'' = a(\,\bullet\,,\omega)$, in the form with $\beta_0$, and \Cref{lem:APrioriBounds} give $\beta_0\norm{\sol{u}-\sol{u}_0}_\U \le \epsilon S_L\norm{\nabla u}_D \le \epsilon S_LC_{\mathtt{P}}\norm{f}_D/a_{\min}$ almost surely. Hence, \eqref{eq:APrioriZero} follows from the Minkowski inequality. Estimate \eqref{eq:APrioriMean} follows from \Cref{lem:Remainder} and the triangle inequality.

    For \eqref{eq:APrioriFirst}, let $\sol{W}_{j,h} \in \U_h$ be the discrete solution with the exact load $-(a_j\nabla u_0,\nabla_h v)_D$. By \Cref{thm:CDG} and \Cref{lem:BestApproximation}, $\norm{\sol{U}_j - \sol{W}_{j,h}}_\U \le C_{\mathtt{Q}}C_{\mathtt{I}}h^s\Lambda_s(\sol{U}_j)$. The difference $\sol{W}_{j,h} - \sol{U}_{j,h}$ solves \eqref{eq:MixedFEM} with $(f,v_h)_D$ replaced by the functional $\DP{\ell,v_h}_{\V^*,\V} := -(a_j\nabla(u_0 - u_{0,h}),\nabla_hv_h)_D$, and $\norm{\ell}_{(\V_h)^*} \le \norm{a_j}_{L^\infty(D)}\norm{\nabla(u_0 - u_{0,h})}_D$. Hence, the stability bound of \Cref{thm:CDG} and the estimate of $\sol{u}_0 - \sol{u}_{0,h}$ above give $\beta_{0,h}\norm{\sol{W}_{j,h} - \sol{U}_{j,h}}_\U \le \norm{a_j}_{L^\infty(D)}C_{\mathtt{Q}}C_{\mathtt{I}}h^s\Lambda_s(\sol{u}_0)$.

    Finally, $\sol{u} - \sol{u}_h^1 = \sol{R} + (\sol{u}_0 - \sol{u}_{0,h}) + \epsilon\sum_jY_j(\sol{U}_j - \sol{U}_{j,h})$. Since $\E[Y_iY_j] = \delta_{ij}$ and $\U$ is a Hilbert space, the last term has $L^2_P(\Omega;\U)$-norm $\epsilon\bigl(\sum_j\norm{\sol{U}_j - \sol{U}_{j,h}}_\U^2\bigr)^{1/2}$, and the Minkowski inequality and \Cref{lem:Remainder} conclude the proof.
\end{proof}

For conforming finite elements of degree one, the rates $h^s + \epsilon$ in \eqref{eq:APrioriZero} and $h^s + \epsilon^2$ in \eqref{eq:APrioriMean} correspond to \cite[Props.~2.3 and 2.5]{GuignardNobilePicasso2016}, and the rate $h^s + \epsilon^2$ in \eqref{eq:APrioriFirst}, where the factor $\epsilon$ in front of $\Lambda_s^1$ only affects the constant, to the one stated in \cite[Sect.~II.C]{GuignardNobilePicasso2016} for the first-order approximation (called second-order approximation there); here they hold in the norm of $\U$.

For the a posteriori counterpart, we take $\Pi_h = \Pi_{\mathrm{F}}$ and $C_\Pi = C_{\mathtt{F}}$ in \Cref{lem:Splitting}. The complementary residual is then bounded by $\osc_a$ and the data oscillation
\begin{equation}\label{eq:OscF}
    \osc(f) := \sup_{v\in\V\setminus\{0\}}\frac{(f, v - \Pi_{\mathrm{F}}v)_D}{\norm{v}_\V}.
\end{equation}
Indeed, by \eqref{eq:Mu} with $\Pi_h = \Pi_{\mathrm{F}}$ and \eqref{eq:FortinDefect},
\begin{equation}\label{eq:MuFEM}
    \mu(\sol{w}_h) \le \osc(f) + (1+C_{\mathtt{F}})\osc_a(\sol{w}_h) \qquad \forall\sol{w}_h \in \U_h.
\end{equation}
The term $\osc_a$ is computable and vanishes if $a_0$ is constant on each element. If $a_0|_T \in W^{1,\infty}(T)$ for all $T \in \T_h$, then the argument given for $\osc_\unc$ in \Cref{sec:Generic} shows that $\osc_a(\sol{w}) \le \max_{T\in\T_h}h_T\norm{\nabla a_0}_{L^\infty(T)}\norm{\nabla w}_D$ is of first order in $h$; in particular, $a_0$ may be discontinuous across interfaces resolved by the mesh. With the element-wise $L^2$-orthogonal projection of $a_0$ onto $\mathcal{P}_1(\T_h)$ in place of $\bar{a}_0$ and $\Delta k \ge d$, the proof of \Cref{lem:Fortin}, with the operator of one degree higher, gives order $h^2$ if $a_0|_T \in W^{2,\infty}(T)$ for all $T \in \T_h$. In contrast, $\osc(f)$ involves a supremum over $\V$. The next proposition shows that it is bounded by the error and $\osc_a$, that it is of first order in $h$ for $f \in L^2(D)$, and that, for $k \ge 2$, it is bounded by a computable quantity up to the factor $1+C_{\mathtt{F}}$. Here and below, $\Pi_T^{m}$ denotes the $L^2(T)$-orthogonal projection onto $\mathcal{P}_m(T)$. Moreover, let $c$ be the constant of the multiplicative trace inequality \cite[Lem.~12.15]{ErnGuermond2021}, which depends only on the shape regularity of $\T_h$, and let $c_{\mathtt{tr}} := c(1+\sqrt{\pi})/\pi$. If $T \in \T_h$, $\Gamma$ is a face of $T$ and $z \in H^1(T)$ has zero mean on $T$, then $\norm{z}_T \le (h_T/\pi)\norm{\nabla z}_T$ \cite{PayneWeinberger1960,Bebendorf2003}, and the multiplicative trace inequality reads $\norm{z}_\Gamma \le c\,(h_T^{-1/2}\norm{z}_T + \norm{z}_T^{1/2}\norm{\nabla z}_T^{1/2})$. Hence
\begin{equation}\label{eq:TraceZeroMean}
    \norm{z}_\Gamma \le c_{\mathtt{tr}}h_T^{1/2}\norm{\nabla z}_T.
\end{equation}

\begin{proposition}[Data oscillation]\label{prop:Oscillation}
    Let \Cref{assum:Coefficient} hold, let $\osc(f)$ be given by \eqref{eq:OscF}, and let $\osc_a$ be given by \eqref{eq:CoefficientOsc}. Then
    \begin{equation*}
        \osc(f) \le (1+C_{\mathtt{F}})\bigl(M_0\norm{\sol{u}_0 - \sol{w}_h}_\U + \osc_a(\sol{w}_h)\bigr) \qquad \forall\sol{w}_h \in \U_h.
    \end{equation*}
    Moreover, with $c_{\mathtt{osc}} := 1/\pi + c_{\mathtt{tr}}d^{-1/2}$,
    \begin{equation}\label{eq:OscFirstOrder}
        \osc(f) \le (1+C_{\mathtt{F}})\,c_{\mathtt{osc}}\left(\sum_{T\in\T_h}h_T^2\norm{f}_T^2\right)^{1/2} \le (1+C_{\mathtt{F}})\,c_{\mathtt{osc}}\,h\norm{f}_D.
    \end{equation}
    If, in addition, $k \ge 2$, then
    \begin{equation*}
        \osc(f) \le \frac{1+C_{\mathtt{F}}}{\pi}\left(\sum_{T\in\T_h}h_T^2\norm{f - \Pi_T^{k-2}f}_T^2\right)^{1/2}.
    \end{equation*}
\end{proposition}

\begin{proof}
    Let $v \in \V$ and $z := v - \Pi_{\mathrm{F}}v$, so that $\norm{z}_\V \le (1+C_{\mathtt{F}})\norm{v}_\V$. Since $(f,z)_D = b_0(\sol{u}_0 - \sol{w}_h, z) + b_0(\sol{w}_h, z)$, the first bound follows from \eqref{eq:Continuity} for $b_0$ and \eqref{eq:FortinDefect}. For \eqref{eq:OscFirstOrder}, let $T \in \T_h$, let $\Gamma$ be a face of $T$ and let $\bar{z}_T$ be the mean of $z$ on $T$. Since $k \ge 1$, \Cref{lem:Fortin} gives $\int_\Gamma z\,\mathrm{d}s = 0$, so that $\bar{z}_T = |\Gamma|^{-1}\int_\Gamma(\bar{z}_T - z)\,\mathrm{d}s$. Because $|T| \le h_T|\Gamma|/d$, where $|T|$ and $|\Gamma|$ are the measures of $T$ and $\Gamma$, the Cauchy--Schwarz inequality and \eqref{eq:TraceZeroMean} give $|T|^{1/2}|\bar{z}_T| \le (h_T/d)^{1/2}\norm{z - \bar{z}_T}_\Gamma \le c_{\mathtt{tr}}d^{-1/2}h_T\norm{\nabla z}_T$. Together with $\norm{z - \bar{z}_T}_T \le (h_T/\pi)\norm{\nabla z}_T$, this yields $\norm{z}_T \le c_{\mathtt{osc}}h_T\norm{\nabla z}_T$. Since $\norm{\nabla z}_T \le (1+C_{\mathtt{F}})\norm{v}_{\V(T)}$, the bound \eqref{eq:OscFirstOrder} follows from $(f,z)_D \le \sum_T\norm{f}_T\norm{z}_T$ and the Cauchy--Schwarz inequality for sums. For the last bound, by \Cref{lem:Fortin}, $z|_T$ is orthogonal to $\mathcal{P}_{k-2}(T)$, which contains the constants since $k \ge 2$. Hence $(f,z)_T = (f - \Pi_T^{k-2}f, z)_T$, and the Poincaré inequality for functions with zero mean on convex domains \cite{PayneWeinberger1960,Bebendorf2003} gives $\norm{z}_T \le (h_T/\pi)\norm{\nabla z}_T \le (h_T/\pi)(1+C_{\mathtt{F}})\norm{v}_{\V(T)}$. The Cauchy--Schwarz inequality for sums concludes the proof.
\end{proof}

Since $\eta_h(\sol{u}_{0,h}) = \norm{r_h}_\V$ by \eqref{eq:MixedFEM}, \Cref{thm:Aposteriori} and \Cref{lem:Splitting} with $\Pi_h = \Pi_{\mathrm{F}}$, combined with \eqref{eq:MuFEM}, give the following a posteriori estimate.

\begin{corollary}[A posteriori estimate]\label{cor:AposterioriFEM}
    Let \Cref{assum:Coefficient} hold, and let $(r_h,\sol{u}_{0,h})$ solve \eqref{eq:MixedFEM}. Then the bounds \eqref{eq:AposterioriU} and \eqref{eq:AposterioriH1} hold for $\sol{w} = \sol{u}_{0,h}$ with $\eta(\sol{w})$ replaced by $C_{\mathtt{F}}\norm{r_h}_\V + \osc(f) + (1+C_{\mathtt{F}})\osc_a(\sol{u}_{0,h})$, where $\osc(f)$ and $\osc_a$ are given by \eqref{eq:OscF} and \eqref{eq:CoefficientOsc}.
\end{corollary}

Unlike the residual estimator of \cite{GuignardNobilePicasso2016}, the spatial part $\norm{r_h}_\V$ is a by-product of \eqref{eq:MixedFEM}, and, for $k \ge 2$, the only unknown constant is the Fortin constant $C_{\mathtt{F}}$. By \eqref{eq:OscFirstOrder}, $\osc(f) = \O(h)$ for every $f \in L^2(D)$ and every $k \ge 1$. For smooth $f$ and $k \ge 2$, \Cref{prop:Oscillation} shows that $\osc(f) = \O(h^{k})$, which is the order of $\norm{r_h}_\V$ for smooth solutions. The estimator is also efficient up to $\osc_a$ and a term of order $\epsilon^2$. Indeed, $\norm{\sol{u}_0 - \sol{u}_{0,h}}_\U \le \norm{\sol{u}_0 - \E[\sol{u}]}_\U + \E[\norm{\sol{u}-\sol{u}_{0,h}}_\U]$, so that \Cref{prop:Oscillation,lem:Remainder} give $\osc(f) \le (1+C_{\mathtt{F}})(M_0\E[\norm{\sol{u}-\sol{u}_{0,h}}_\U^2]^{1/2} + M_0C_{\mathtt{R}}\epsilon^2 + \osc_a(\sol{u}_{0,h}))$, and $\norm{r_h}_\V \le M\,\E[\norm{\sol{u}-\sol{u}_{0,h}}_\U^2]^{1/2}$ by \eqref{eq:AposterioriLower}. Moreover, since $\mathcal{P}_k(\T_h) \subset \V_h$, the additional assumption of \Cref{cor:EquivalenceUnc} holds for $w = u_{0,h}$, so that $\eta_\unc(u_{0,h})$ and $\eta_{\unc,h}(u_{0,h})$ are equivalent up to $\osc_\unc(u_{0,h})$.

The first-order approximation \eqref{eq:FirstOrder} is treated in the same way, with \Cref{thm:AposterioriFirst} in place of \Cref{thm:Aposteriori}. However, the loads of the sensitivity problems are not orthogonal to $v - \Pi_{\mathrm{F}}v$, and the complementary terms are bounded by oscillations of the fluxes $\tau_j := a_j\nabla u_{0,h}$, $j = 1,\dots,L$. For a face $\Gamma$ of $T$, let $\Pi_\Gamma^{m}$ denote the $L^2(\Gamma)$-orthogonal projection onto $\mathcal{P}_m(\Gamma)$, let $n_T$ be the outward unit normal of $T$, and let
\begin{equation}\label{eq:OscJ}
    \osc_j^2 := \sum_{T\in\T_h}\Biggl(\frac{h_T}{\pi}\norm{\div \tau_j - \Pi_T^{k-2}\div \tau_j}_T + c_{\mathtt{tr}}h_T^{1/2}\sum_{\Gamma\subset\partial T}\norm{\tau_j\cdot n_T - \Pi_\Gamma^{k-1}(\tau_j\cdot n_T)}_\Gamma\Biggr)^2.
\end{equation}

\begin{corollary}[A posteriori estimate for the first-order approximation]\label{cor:AposterioriFEMFirst}
    Let \Cref{assum:Coefficient} hold, let $k \ge 2$, let $a_j|_T \in W^{1,\infty}(T)$ for all $T \in \T_h$ and $j = 1,\dots,L$, and let $\sol{u}_h^1$ be given by \eqref{eq:FirstOrder}. Then the bounds \eqref{eq:AposterioriFirstU} and \eqref{eq:AposterioriFirstH1} hold for $\sol{w}^1 = \sol{u}_h^1$ with $\eta^1(\sol{w}^1)$ replaced by
    \begin{multline*}
        \Biggl(\bigl(C_{\mathtt{F}}\norm{r_h}_\V + \osc(f) + (1+C_{\mathtt{F}})\osc_a(\sol{u}_{0,h})\bigr)^2 \\
        + \epsilon^2\sum_{j=1}^L\bigl(C_{\mathtt{F}}\norm{r_{j,h}}_\V + (1+C_{\mathtt{F}})(\osc_j + \osc_a(\sol{U}_{j,h}))\bigr)^2\Biggr)^{1/2},
    \end{multline*}
    where $\osc(f)$, $\osc_a$ and $\osc_j$ are given by \eqref{eq:OscF}, \eqref{eq:CoefficientOsc} and \eqref{eq:OscJ}.
\end{corollary}

\begin{proof}
    We apply \Cref{thm:AposterioriFirst} with $\sol{w}_0 = \sol{u}_{0,h}$ and $\sol{W}_j = \sol{U}_{j,h}$. By \Cref{lem:Splitting} with $\Pi_h = \Pi_{\mathrm{F}}$, \eqref{eq:MuFEM} and $\eta_h(\sol{u}_{0,h}) = \norm{r_h}_\V$, the term $\eta(\sol{u}_{0,h})$ is bounded by $C_{\mathtt{F}}\norm{r_h}_\V + \osc(f) + (1+C_{\mathtt{F}})\osc_a(\sol{u}_{0,h})$. Let $\DP{\ell_j,v}_{\V^*,\V} := -(\tau_j,\nabla_hv)_D - b_0(\sol{U}_{j,h},v)$ be the functional in the definition \eqref{eq:EtaFirst} of $\eta_j(\sol{u}_h^1)$. By the definition of the discrete sensitivities, $\norm{\ell_j}_{(\V_h)^*} = \norm{r_{j,h}}_\V$. Let $v \in \V$, $z := v - \Pi_{\mathrm{F}}v$ and $T \in \T_h$. Since $\tau_j|_T \in W^{1,\infty}(T)^d$, integration by parts and the moment conditions of \Cref{lem:Fortin} give
    \begin{equation*}
        (\tau_j,\nabla z)_T = -\bigl(\div \tau_j - \Pi_T^{k-2}\div \tau_j, z\bigr)_T + \sum_{\Gamma\subset\partial T}\int_\Gamma\bigl(\tau_j\cdot n_T - \Pi_\Gamma^{k-1}(\tau_j\cdot n_T)\bigr)z\,\mathrm{d}s.
    \end{equation*}
    Since $z|_T$ has zero mean, $\norm{z}_T \le (h_T/\pi)\norm{\nabla z}_T$ \cite{PayneWeinberger1960,Bebendorf2003} and $\norm{z}_\Gamma \le c_{\mathtt{tr}}h_T^{1/2}\norm{\nabla z}_T$ by \eqref{eq:TraceZeroMean}. Together with $\norm{\nabla z}_T \le (1+C_{\mathtt{F}})\norm{v}_{\V(T)}$ and the Cauchy--Schwarz inequality for sums, this gives $|(\tau_j,\nabla_hz)_D| \le (1+C_{\mathtt{F}})\,\osc_j\norm{v}_\V$. By \eqref{eq:FortinDefect}, we then obtain $\norm{\ell_j\circ(I-\Pi_{\mathrm{F}})}_{\V^*} \le (1+C_{\mathtt{F}})(\osc_j + \osc_a(\sol{U}_{j,h}))$. Hence, \Cref{lem:Splitting} yields $\eta_j(\sol{u}_h^1) \le C_{\mathtt{F}}\norm{r_{j,h}}_\V + (1+C_{\mathtt{F}})(\osc_j + \osc_a(\sol{U}_{j,h}))$.
\end{proof}

In this estimate, $\osc_j$ is computable up to $c_{\mathtt{tr}}$ and is multiplied by $\epsilon$.

\section{Neural network approximation}\label{sec:NN}

We now take as trial class a set of functions generated by a neural network. As in \cite{Fuhrer2025Posteriori}, we avoid a second network for the skeleton unknown and integrals over $\partial\T_h$ by tying the flux to the scalar output. For a parameter vector $\theta \in \Theta$, where $\Theta$ is the set of admissible parameters, let $u_\theta$ be the network output, and let $\mathcal{M}_\Theta := \{\sol{u}_\theta := (u_\theta,\gamma_n(a_0\nabla u_\theta)) : \theta\in\Theta\}$.
An analogue of the Fortin property in \Cref{lem:Fortin} cannot be expected on $\mathcal{M}_\Theta$. Instead, we bound the complementary residual $\mu$ by a computable estimator. The setting is fixed by the following assumption, whose first part guarantees that $\mathcal{M}_\Theta \subset \U$.

\begin{assumption}[Networks and test space]\label{assum:NN}
    For every $\theta \in \Theta$, $u_\theta \in H_0^1(D)$ and $a_0\nabla u_\theta \in H(\div,D)$. Moreover, the test space is $\V_h := \mathcal{P}_m(\T_h)$ for some $m \ge 0$, and $\Pi_h$ is the element-wise $L^2$-orthogonal projection onto $\V_h$, that is, $(\Pi_hv)|_T := \Pi_T^m(v|_T)$ for $T \in \T_h$.
\end{assumption}

In practice, the boundary condition is imposed by a fixed factor, $u_\theta := \varphi \mathcal{N}_\theta$, where $\mathcal{N}_\theta$ is a feed-forward network with a smooth activation function and $\varphi \in C^2(\overline{D})$ vanishes on $\partial D$. Then $u_\theta \in C^2(\overline{D})$, and the first part of \Cref{assum:NN} holds if $a_0 \in W^{1,\infty}(D)$. Since $\Pi_T^m$ preserves constants, an inverse inequality $h_T\norm{\nabla p}_T \le C_{\mathtt{inv}}\norm{p}_T$ on $\mathcal{P}_m(T)$ and the Poincaré inequality of \cite{PayneWeinberger1960,Bebendorf2003} give $\norm{\nabla\Pi_T^mv}_T \le (C_{\mathtt{inv}}/\pi)\norm{\nabla v}_T$ for all $T \in \T_h$, so that $\norm{\Pi_hv}_\V \le C_\Pi\norm{v}_\V$ with $C_\Pi \le \max\{1,C_{\mathtt{inv}}/\pi\}$; moreover, $C_\Pi = 1$ for $m = 0$. The flux is tied to the network because the residual then reduces to the strong residual $\mathcal{R}_\theta := f + \div(a_0\nabla u_\theta)$, which belongs to $L^2(D)$ under \Cref{assum:NN}. Indeed, \eqref{eq:TraceOperator} shows that $\DP{\gamma_n(a_0\nabla u_\theta),v}_{\partial\T_h}$ is the sum of $(\div(a_0\nabla u_\theta),v)_D$ and $(a_0\nabla u_\theta,\nabla_hv)_D$ for $v \in \V$, and the last term cancels with the first term of $b_0(\sol{u}_\theta,v)$, so that
\begin{equation}\label{eq:Localization}
    \DP{F - B_0\sol{u}_\theta,v}_{\V^*,\V} = (\mathcal{R}_\theta, v)_D \qquad \forall v \in \V.
\end{equation}
The bound of the complementary residual in the next proposition is obtained in the proof of \cite[Th.~18]{Fuhrer2025Posteriori} with $h_T$ in place of $h_T/\pi$, from the estimate $\norm{v - \Pi_T^mv}_T \le h_T\norm{\nabla v}_T$, and that theorem is stated up to generic constants. Since the factor $1/\pi$ enters the estimator, we include the short proof.

\begin{proposition}[A posteriori bound for networks]\label{prop:NNBound}
    Let \Cref{assum:NN} hold, let $\mathcal{R}_\theta$ be the strong residual in \eqref{eq:Localization}, and let
    \begin{equation*}
        \rho(\sol{u}_\theta) := \left(\sum_{T\in\T_h}h_T^2\norm{\mathcal{R}_\theta - \Pi_T^m\mathcal{R}_\theta}_T^2\right)^{1/2}.
    \end{equation*}
    Then $\mu(\sol{u}_\theta) \le \rho(\sol{u}_\theta)/\pi$. Consequently, $\eta(\sol{u}_\theta) \le C_\Pi\eta_h(\sol{u}_\theta) + \rho(\sol{u}_\theta)/\pi$.
\end{proposition}

\begin{proof}
    Let $v \in \V$. As in the proof of \cite[Th.~18]{Fuhrer2025Posteriori}, \eqref{eq:Localization} and the orthogonality of $v - \Pi_T^mv$ to $\mathcal{P}_m(T)$ give $\DP{F - B_0\sol{u}_\theta,v - \Pi_hv}_{\V^*,\V} = \sum_T(\mathcal{R}_\theta - \Pi_T^m\mathcal{R}_\theta, v - \Pi_T^mv)_T$. Since $\Pi_T^m$ is the best approximation in $\mathcal{P}_m(T) \supset \mathcal{P}_0(T)$ and $T$ is convex, $\norm{v - \Pi_T^mv}_T \le \norm{v - \Pi_T^0v}_T \le (h_T/\pi)\norm{\nabla v}_T$ \cite{PayneWeinberger1960,Bebendorf2003}. The Cauchy--Schwarz inequality gives the bound of $\mu(\sol{u}_\theta)$, and \Cref{lem:Splitting} gives the bound of $\eta(\sol{u}_\theta)$.
\end{proof}

Combining \Cref{prop:NNBound} with \Cref{thm:Aposteriori}, we obtain an error bound for the network as an approximation of the random solution.

\begin{corollary}[Total error of a network]\label{cor:NNTotal}
    Let \Cref{assum:Coefficient,assum:NN} hold. Then the bounds \eqref{eq:AposterioriU} and \eqref{eq:AposterioriH1} hold for $\sol{w} = \sol{u}_\theta$ with $\eta(\sol{w})$ replaced by $C_\Pi\eta_h(\sol{u}_\theta) + \rho(\sol{u}_\theta)/\pi$.
\end{corollary}

Minimizing $\eta_h$ alone does not control the part of $\mathcal{R}_\theta$ that is orthogonal to $\mathcal{P}_m(\T_h)$ \cite{Fuhrer2025Posteriori}. We therefore train with the augmented loss $\mathcal{L}_\aug$ and compare it with the loss $\mathcal{L}_\eta$ of RVPINNs \cite{Rojas2024Robust}, where
\begin{equation}\label{eq:Losses}
    \mathcal{L}_\aug(\theta) := \bigl(\eta_h(\sol{u}_\theta)^2 + \rho(\sol{u}_\theta)^2\bigr)^{1/2} \quad\text{and}\quad \mathcal{L}_\eta(\theta) := \eta_h(\sol{u}_\theta).
\end{equation} By the Cauchy--Schwarz inequality in $\mathbb{R}^2$, $C_\Pi\eta_h + \rho/\pi \le (C_\Pi^2 + \pi^{-2})^{1/2}\mathcal{L}_\aug$. Hence, by \Cref{thm:WellPosedness} for $b_0$, $F = B_0\sol{u}_0$ and \Cref{prop:NNBound}, we obtain $\beta_0\norm{\sol{u}_0 - \sol{u}_\theta}_\U \le \eta(\sol{u}_\theta) \le (C_\Pi^2 + \pi^{-2})^{1/2}\mathcal{L}_\aug(\theta)$, so that $\sol{u}_\theta \to \sol{u}_0$ in $\U$ whenever $\mathcal{L}_\aug(\theta) \to 0$ along a sequence of parameters. This statement neither assumes that $\mathcal{L}_\aug$ has a minimizer on $\Theta$ nor that a particular optimizer converges. The square root does not change the minimizers, but it changes the gradient.

Both losses are computed element by element. Let $\{\phi_{T,i}\}_{i}$ be a basis of $\mathcal{P}_m(T)$, let $\mathbf{A}_T$ be its Gram matrix in the inner product of $\V(T)$, and let $\boldsymbol{\lambda}_T := ((\mathcal{R}_\theta,\phi_{T,i})_T)_i$. Since $\V_h$ is broken, \eqref{eq:Localization} gives
\begin{equation}\label{eq:EtaLocal}
    \eta_h(\sol{u}_\theta)^2 = \sum_{T\in\T_h}\boldsymbol{\lambda}_T^\top \mathbf{A}_T^{-1}\boldsymbol{\lambda}_T,
\end{equation}
and $\Pi_T^m\mathcal{R}_\theta$ is computed with the local mass matrices. The residual $\mathcal{R}_\theta$ involves second derivatives of $u_\theta$, which are computed by automatic differentiation at quadrature points, and the gradient of the loss with respect to $\theta$ is obtained by automatic differentiation of \eqref{eq:Losses}. In contrast, the random coefficient does not enter the training. Once a network $u_\theta$ has been trained for the nominal problem, the bound of \Cref{cor:NNTotal} for the random problem only requires the integrals in $\eta_\unc(u_\theta)$.

\section{Numerical experiments}\label{sec:Numerics}

We now illustrate the results of \Cref{sec:Generic,sec:FEM,sec:NN} with three finite element and three neural network experiments. The codes are written in Python, with Netgen/NGSolve (\url{https://ngsolve.org}) for the finite element computations and PyTorch in double precision for the networks, and all random quantities are generated with fixed seeds.

We take $D = (0,1)^2$ and the coefficient of the two-dimensional example of \cite[Sect.~V.C]{GuignardNobilePicasso2016}, that is, $a_0 = 1$, $L = 5$, independent $Y_j \sim \mathcal{U}(-\sqrt{3},\sqrt{3})$, so that $\E[Y_j] = 0$, $\E[Y_j^2] = 1$ and $\norm{Y_j}_{L^\infty_P(\Omega)} = \sqrt{3}$, and $a_j(\bx) := (\cos(2\pi jx_1) + \cos(2\pi jx_2))/(\pi j)^2$ for $j = 1,\dots,5$.
Then $\norm{a_j}_{L^\infty(D)} = 2/(\pi j)^2$, $S_5 = (2\sqrt{3}/\pi^2)\sum_{j=1}^5j^{-2} \approx 0.5137$, \Cref{assum:Coefficient} holds for $\overline{\epsilon} < 1/S_5 \approx 1.947$, and $a_{\min} = 1 - \overline{\epsilon}S_5$. The constants $S_L$ remain bounded as $L \to \infty$, with limit $1/\sqrt{3}$. Finally, the Poincaré constant of $D$ is $C_{\mathtt{P}} = 1/(\pi\sqrt{2})$. We consider two right-hand sides with known nominal solutions:
\begin{itemize}
    \item Problem 1: $f = x_1(1-x_1) + x_2(1-x_2)$ and $u_0 = \tfrac12x_1(1-x_1)x_2(1-x_2)$;
    \item Problem 2: $f = 8\pi^2\sin(2\pi x_1)\sin(2\pi x_2)$ and $u_0 = \sin(2\pi x_1)\sin(2\pi x_2)$.
\end{itemize}
We report the error $E(w) := \E[\norm{\nabla(u - w)}_D^2]^{1/2}$ of an approximation $w$, deterministic or random, estimated by Monte Carlo with $M_{\mathtt{MC}} = 500$ independent samples of $(Y_1,\dots,Y_5)$. In Experiments 1--3, the relative standard error of these estimates, computed from the sample variance, is at most $2.1\%$ for $E(u_{0,h})$ and $3.3\%$ for $E(u_h^1)$. Unless stated otherwise, for each sample, $u$ is replaced by a conforming Galerkin approximation of degree $4$ on the current mesh, computed from the matrices of $a_0$ and $a_1,\dots,a_5$, which are assembled once. For $\epsilon = 0$ and the finest mesh of Experiment 1, this reference has an error of about $10^{-5}$ in Problem 2.

As computable estimator we use the last bound in \eqref{eq:AposterioriH1} combined with \Cref{lem:Splitting},
\begin{equation}\label{eq:EtaTot}
    \eta_\tot := \frac{1}{a_{\min}}\Bigl((1+C_{\mathtt{P}}^2)\bigl(\eta_h + \mu_\star\bigr)^2 + \eta_\unc^2\Bigr)^{1/2},
\end{equation}
where $\mu_\star := 0$ for finite elements and $\mu_\star := \rho/\pi$ for networks. That is, we set $C_\Pi = 1$ in \Cref{cor:NNTotal}, and we set $C_{\mathtt{F}} = 1$ and omit $\osc(f)$ in \Cref{cor:AposterioriFEM}, where $\osc_a = 0$ because $a_0 = 1$; the constant $C_{\mathtt{F}}$ is not known explicitly, and the computable bound of $\osc(f)$ in \Cref{prop:Oscillation} is of the same order as $\eta_h$ in our examples but contains the factor $1 + C_{\mathtt{F}}$. Similarly, for the first-order approximation \eqref{eq:FirstOrder}, we use the last bound in \eqref{eq:AposterioriFirstH1},
\begin{equation}\label{eq:EtaTotFirst}
    \eta_\tot^1 := \frac{1}{a_{\min}}\left((1+C_{\mathtt{P}}^2)^{1/2}\left(\eta_h^2 + \epsilon^2\sum_{j=1}^L\norm{r_{j,h}}_\V^2\right)^{1/2} + \eta_{\mathrm{rem}}(\sol{u}_h^1)\right),
\end{equation}
where $\eta_{\mathrm{rem}}$ is computed exactly from the independence of $Y_1,\dots,Y_5$ and $\E[Y_j^4] = 9/5$; this is the bound of \Cref{cor:AposterioriFEMFirst} with $C_{\mathtt{F}} = 1$ and without the oscillation terms. Hence, $\eta_\tot$ and $\eta_\tot^1$ are estimators, not guaranteed upper bounds, and we report the effectivity indices $\mathrm{eff} := \eta_\tot/E(u_{0,h})$ and $\mathrm{eff}^1 := \eta_\tot^1/E(u_h^1)$.

\subsection{Finite element experiments}

We use structured meshes of $N\times N$ squares, each divided into two triangles, so that $h = \sqrt{2}/N$, and the spaces \eqref{eq:FEMSpaces} with $k = 2$ and $\Delta k = 1$. The interior degrees of freedom of $\RT_1(\T_h)$ have zero normal trace and are removed, since otherwise the matrix of \eqref{eq:MixedFEM} is singular. On the finest mesh, $N = 32$, we have $\dim\U_h = 10241$ and $\dim\V_h = 20480$.

\begin{figure}[htbp]
    \centering
    \includegraphics[width=\textwidth]{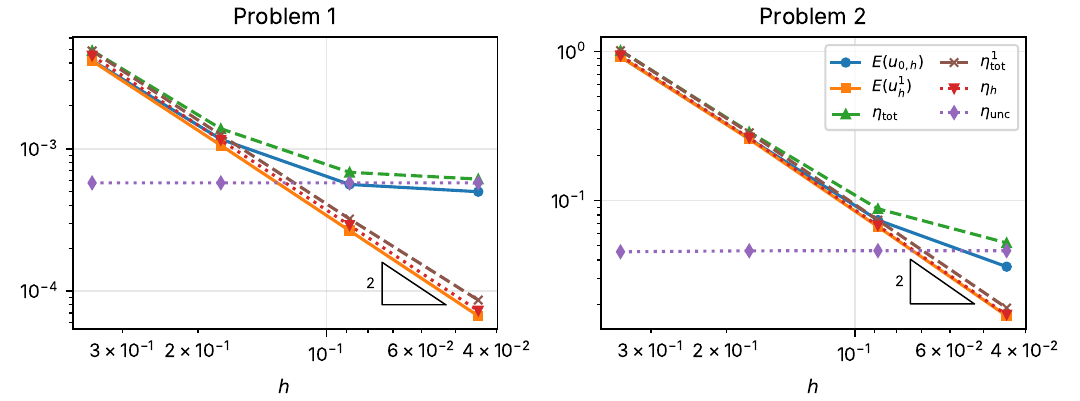}\par
    \caption{Experiment 1 ($\epsilon = 0.1$). Errors of the nominal and first-order approximations, estimators \eqref{eq:EtaTot} and \eqref{eq:EtaTotFirst}, and the components $\eta_h$ and $\eta_\unc$ versus $h$. The triangle indicates the slope $2$.}
    \label{fig:Exp1}
\end{figure}

\emph{Experiment 1: fixed $\epsilon$.} We take $\epsilon = \overline{\epsilon} = 0.1$, so that $a_{\min} \approx 0.949$, and $N = 4,8,16,32$; all values are listed in \Cref{tab:Exp1}. \Cref{fig:Exp1} confirms \Cref{thm:APriori}. The error of the first-order approximation decays at the optimal rate, with observed rates $1.97$, $1.99$ and $1.99$ in Problem 1 and $1.83$, $1.95$ and $1.99$ in Problem 2. In contrast, the nominal approximation follows this rate only until the spatial error reaches the size of the perturbation error, and then stagnates; in the last step, its rate drops to $0.17$ in Problem 1 and to $1.04$ in Problem 2. The estimator $\eta_\tot$ reproduces this transition, because $\eta_h$ decays at the rate of the spatial error and $\eta_\unc$ is nearly constant, and the stagnation starts where $\eta_h$ and $\eta_\unc$ cross. Its effectivity index lies between $1.10$ and $1.44$, and $\eta_h$ differs from the nominal error $\norm{\nabla(u_0 - u_{0,h})}_D$ by less than $10\%$ on all meshes. The estimator $\eta_\tot^1$ decays with $E(u_h^1)$, with effectivity indices between $1.10$ and $1.29$; here $\eta_{\mathrm{rem}}$ is about $7.4\times10^{-6}$ in Problem 1 and $4.8\times10^{-4}$ in Problem 2, so that the estimator is dominated by the spatial residuals.

\begin{table}[htbp]
    \centering
    \caption{Experiment 1 ($\epsilon = 0.1$): errors, estimators and effectivity indices. Here $\mathrm{dof} := \dim\U_h + \dim\V_h$ is the size of the linear system \eqref{eq:MixedFEM}, and $E_\U(\sol{u}_{0,h}) := \E[\norm{\sol{u}-\sol{u}_{0,h}}_\U^2]^{1/2}$ is the error in the norm of $\U$, whose flux part is computed as described in the text.}
    \label{tab:Exp1}
    \footnotesize
    \setlength{\tabcolsep}{2pt}
    \begin{tabular}{rrrcccccccc}
        \toprule
        P. & $N$ & dof & $E(u_{0,h})$ & $E(u_h^1)$ & $E_\U(\sol{u}_{0,h})$ & $\eta_h$ & $\eta_\unc$ & $\eta_\tot$ & eff & eff$^1$ \\
        \midrule
        1 & 4 & 481 & $4.17\cdot10^{-3}$ & $4.14\cdot10^{-3}$ & $4.56\cdot10^{-3}$ & $4.49\cdot10^{-3}$ & $5.75\cdot10^{-4}$ & $4.89\cdot10^{-3}$ & 1.17 & 1.18 \\
         & 8 & 1921 & $1.17\cdot10^{-3}$ & $1.06\cdot10^{-3}$ & $1.29\cdot10^{-3}$ & $1.15\cdot10^{-3}$ & $5.76\cdot10^{-4}$ & $1.38\cdot10^{-3}$ & 1.19 & 1.18 \\
         & 16 & 7681 & $5.61\cdot10^{-4}$ & $2.66\cdot10^{-4}$ & $6.53\cdot10^{-4}$ & $2.90\cdot10^{-4}$ & $5.76\cdot10^{-4}$ & $6.83\cdot10^{-4}$ & 1.22 & 1.21 \\
         & 32 & 30721 & $4.99\cdot10^{-4}$ & $6.68\cdot10^{-5}$ & $5.90\cdot10^{-4}$ & $7.27\cdot10^{-5}$ & $5.76\cdot10^{-4}$ & $6.12\cdot10^{-4}$ & 1.23 & 1.29 \\
        \midrule
        2 & 4 & 481 & $9.20\cdot10^{-1}$ & $9.20\cdot10^{-1}$ & $9.53\cdot10^{-1}$ & $9.37\cdot10^{-1}$ & $4.53\cdot10^{-2}$ & $1.01\cdot10^{0}$ & 1.10 & 1.10 \\
         & 8 & 1921 & $2.60\cdot10^{-1}$ & $2.58\cdot10^{-1}$ & $2.69\cdot10^{-1}$ & $2.63\cdot10^{-1}$ & $4.60\cdot10^{-2}$ & $2.88\cdot10^{-1}$ & 1.11 & 1.10 \\
         & 16 & 7681 & $7.40\cdot10^{-2}$ & $6.68\cdot10^{-2}$ & $8.31\cdot10^{-2}$ & $6.80\cdot10^{-2}$ & $4.61\cdot10^{-2}$ & $8.81\cdot10^{-2}$ & 1.19 & 1.11 \\
         & 32 & 30721 & $3.60\cdot10^{-2}$ & $1.68\cdot10^{-2}$ & $5.01\cdot10^{-2}$ & $1.72\cdot10^{-2}$ & $4.61\cdot10^{-2}$ & $5.20\cdot10^{-2}$ & 1.44 & 1.13 \\
        \bottomrule
    \end{tabular}
\end{table}

Since the bounds of \Cref{sec:Generic,sec:FEM} are stated in the norm of $\U$, we also measured the flux part of the error. By \Cref{lem:Duality}, $\nsk{\hat{\xi}}$ is a supremum over $\V$, which decouples into suprema over $H^1(T)$, $T \in \T_h$. We replace $H^1(T)$ by $\mathcal{P}_5(T)$, which changes the values by less than $0.2\%$ compared with $\mathcal{P}_8(T)$ in Problem 2 with $N = 8$, and we evaluate $\DP{\hat{q},v}_{\partial\T_h} = (a\nabla u,\nabla_hv)_D - (f,v)_D$ with the reference solution in place of $u$, which changes the flux norm by at most $a_{\max}$ times the error of the gradient of the reference. The errors $E_\U(\sol{w}) := \E[\norm{\sol{u}-\sol{w}}_\U^2]^{1/2}$ of the first-order approximation decay with rates $1.97$, $1.99$ and $1.99$ in Problem 1 and $1.84$, $1.95$ and $1.99$ in Problem 2, and their flux part is between $23\%$ and $46\%$ of the gradient part. For the nominal approximation in Problem 2 with $N = 32$, however, the flux part ($3.5\cdot10^{-2}$) is as large as the gradient part, and $E_\U(\sol{u}_{0,h}) = 5.0\cdot10^{-2}$ exceeds $E(u_{0,h})$ by $39\%$. The last bounds in \eqref{eq:AposterioriU} and \eqref{eq:AposterioriFirstU}, with the same simplifications as in \eqref{eq:EtaTot} and \eqref{eq:EtaTotFirst}, have effectivity indices with respect to $E_\U$ between $2.35$ and $2.61$ on all meshes. They are larger than eff and eff$^1$ because the factor $1/\beta \approx 2.39$ replaces $1/a_{\min} \approx 1.05$. In contrast, by \Cref{tab:Exp1}, the ratio of $(\eta_h^2 + \eta_\unc^2)^{1/2}$ to $E_\U(\sol{u}_{0,h})$ lies between $0.98$ and $1.00$ on all meshes. Up to the terms omitted in \eqref{eq:EtaTot}, the bound \eqref{eq:AposterioriU} states that this ratio is at least $\beta \approx 0.42$, and, up to $\osc_\unc(u_{0,h})$, the bound \eqref{eq:UncEfficiency} states that it is at most $\kappa_hM$, with $M \approx 1.45$ and $\kappa_h \le 1.01$. Hence, both constants are pessimistic in this example. Moreover, $\eta_{\unc,h}(u_{0,h})$ is smaller than $\eta_\unc(u_{0,h})$ by less than $2\%$ on all meshes, in agreement with \Cref{cor:EquivalenceUnc}, and $\osc_\unc(u_{0,h})$ decays with rate $1$, from at most $56\%$ of $\eta_\unc(u_{0,h})$ for $N = 4$ to about $7\%$ for $N = 32$.

\begin{figure}[htbp]
    \centering
    \includegraphics[width=\textwidth]{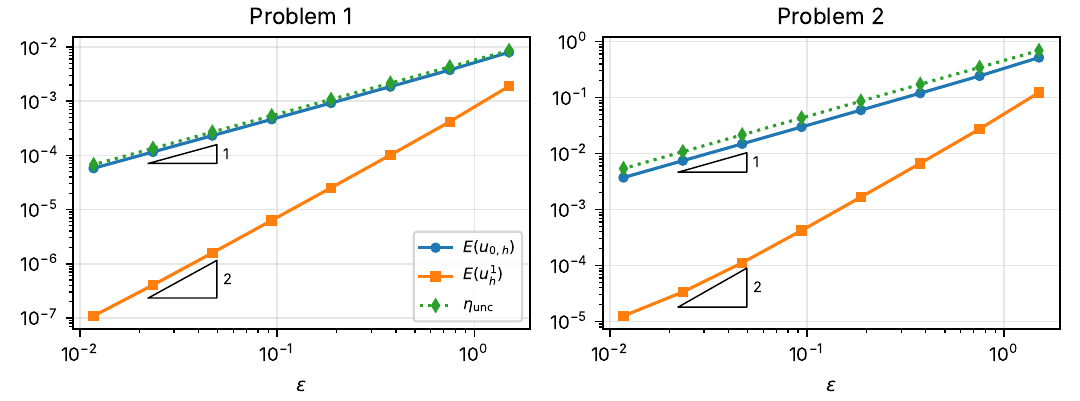}\par
    \caption{Experiment 2 ($N = 16$, reference with the same discrete spaces). Errors of the nominal and first-order approximations and $\eta_\unc$ versus $\epsilon$. The triangles indicate the slopes $1$ and $2$.}
    \label{fig:Exp2}
\end{figure}

\emph{Experiment 2: $\epsilon \to 0$ on a fixed mesh.} To study the error of the expansion for a fixed discretization, we take $N = 16$ and $\epsilon = 1.5\cdot2^{-i}$, $i = 0,\dots,7$, and replace the reference by the minimum residual solution of the perturbed problem in the same spaces. \Cref{fig:Exp2} shows rates $1$ for $u_{0,h}$ and $2$ for $u_h^1$, in agreement with \Cref{lem:Remainder} and \Cref{thm:APriori}; the error of $u_h^1$ decreases by about four orders of magnitude. Moreover, the ratio $E(u_{0,h})/\eta_\unc$ tends to $0.86$ in Problem 1 and to $0.69$ in Problem 2, so that $\eta_\unc$ is a sharp estimator of the perturbation error. Let $u_h^\epsilon$ denote the reference of this experiment. Since $\E[Y_j] = 0$, the first-order Taylor expansion of $u_h^\epsilon$ at $\epsilon = 0$ has mean $u_{0,h}$ and a remainder of order $\epsilon^2$. Hence, $\E[u_h^\epsilon] - u_{0,h}$ is of order $\epsilon^2$, which is the discrete counterpart of the term $C_{\mathtt{R}}\epsilon^2$ in \eqref{eq:APrioriMean}. For the smallest values of $\epsilon$ in Problem 2, the rate of $E(u_h^1)$ drops to $1.73$ and $1.42$. In this experiment, the discrete sensitivities are not the derivatives of the reference with respect to the random variables. Indeed, differentiating both equations of \eqref{eq:MixedFEM}, with the perturbed form $b$ in place of $b_0$, with respect to $\epsilon Y_j$ at $\epsilon = 0$ gives the problem that defines $\sol{U}_{j,h}$, except that the right-hand side of the second equation is $-(a_j\nabla w_h,\nabla_hr_h)_D$ instead of zero. Subtracting the two problems, testing with the difference of their solutions and using \eqref{eq:DiscreteInfSup}, we obtain that its component in $\U_h$ is at most $\norm{a_j}_{L^\infty(D)}\norm{r_h}_\V/\beta_{0,h}^2$ in the norm of $\U$. Hence, $E(u_h^1)$ contains a contribution of order at most $\epsilon\norm{r_h}_\V$, which may become significant when $\epsilon \lesssim \norm{r_h}_\V$, and $\norm{r_h}_\V$ is larger in Problem 2. With the derivatives of the reference in place of $\sol{U}_{j,h}$, the rates in these two steps are $2.00$.

\begin{figure}[htbp]
    \centering
    \includegraphics[width=\textwidth]{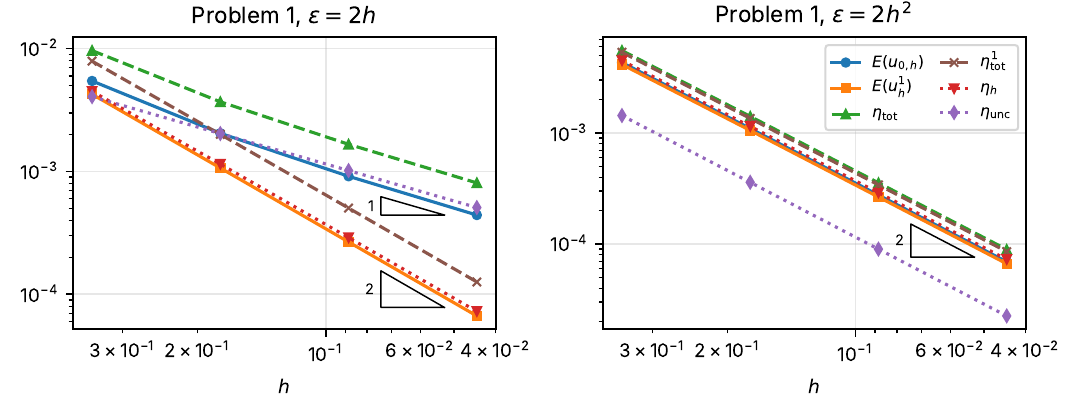}\par
    \caption{Experiment 3 (Problem 1, $\epsilon$ coupled to $h$). Errors, estimators \eqref{eq:EtaTot} and \eqref{eq:EtaTotFirst}, and the components $\eta_h$ and $\eta_\unc$ versus $h$ for $\epsilon = 2h$ (left) and $\epsilon = 2h^2$ (right).}
    \label{fig:Exp3}
\end{figure}

\emph{Experiment 3: $\epsilon$ coupled to $h$.} For Problem 1, we take $\epsilon = 2h$ and $\epsilon = 2h^2$, with $\overline{\epsilon}$ the value on the coarsest mesh, that is, $a_{\min} \approx 0.637$ and $a_{\min} \approx 0.872$, respectively. By \Cref{thm:APriori}, $E(u_{0,h}) = \O(h^2 + \epsilon)$ and $E(u_h^1) = \O(h^2 + \epsilon^2)$. For $\epsilon = 2h$, \Cref{fig:Exp3} shows that $E(u_{0,h})$ decays with rates $1.41$, $1.16$ and $1.05$, approaching $1$, whereas $E(u_h^1)$ keeps the rate $2$. The estimators follow the respective errors, with effectivity indices between $1.77$ and $1.83$ for $\eta_\tot$ and between $1.86$ and $1.89$ for $\eta_\tot^1$; they are larger than in Experiment 1 because $a_{\min}$ is fixed by the largest perturbation, $\overline{\epsilon} \approx 0.707$. For $\epsilon = 2h^2$, all quantities decay with rate $2$, and both effectivity indices are $1.28$ or $1.29$ on all meshes. Hence the first-order approximation allows perturbations of size $\O(h)$ without loss of accuracy, and $\eta_\tot^1$ detects this.

\emph{A discontinuous nominal coefficient.} The results of \Cref{sec:FEM} do not require the mesh to resolve $a_0$. As an illustration, we consider the nominal problem with $a_0 = 10$ in the disc of radius $0.3$ centered at $\bx_c := (1/2,1/2)$ and $a_0 = 1$ elsewhere. We take $u_0 := p/a_0$ and $f := -\Delta p$, with $p(\bx) := (|\bx - \bx_c|^2 - 0.09)\,x_1(1-x_1)x_2(1-x_2)$, so that $u_0$ and $a_0\nabla u_0 = \nabla p$ are continuous, whereas $\nabla u_0$ is discontinuous across the circle. The structured meshes with $N = 4,\dots,64$ do not resolve the circle, and the integrals that involve $a_0$ are computed with a composite rule with $768$ points per element. For $N \ge 8$, the error $\norm{\nabla(u_0 - u_{0,h})}_D$ decreases from $4.7\times10^{-3}$ to $1.6\times10^{-3}$, and the rates of the error, of $\eta_h$ and of $\osc_a(\sol{u}_{0,h})$ lie between $0.37$ and $0.67$. Moreover, on these meshes, the ratio of $(1+C_{\mathtt{P}}^2)^{1/2}\eta_h$ to the error lies between $0.85$ and $0.91$, and $\osc_a(\sol{u}_{0,h})$ is between $2.1$ and $2.5$ times the error. Hence, in this example, the term $\osc_a$ in \Cref{cor:AposterioriFEM} is of the order of the error, and $\eta_h$ alone is not an upper bound.

\emph{Cost.} The first-order approximation requires one sparse LU factorization of the matrix of \eqref{eq:MixedFEM} and $L+1 = 6$ forward and backward substitutions, and the estimators \eqref{eq:EtaTot} and \eqref{eq:EtaTotFirst} only add the integrals in $\eta_\unc$ and $\eta_{\mathrm{rem}}$. In contrast, the Monte Carlo reference requires $M_{\mathtt{MC}} = 500$ factorizations, which dominate the total cost.

\subsection{Neural network experiments}

We consider Problem 2 only, since the nominal solution of Problem 1 is $\varphi/2$ with $\varphi := x_1(1-x_1)x_2(1-x_2)$, which belongs to the trial class with a constant network. The network $\mathcal{N}_\theta$ has four hidden layers of width $30$ with $\tanh$ activation ($2911$ parameters), the trial function is $u_\theta = \varphi \mathcal{N}_\theta$, and the test space is $\mathcal{P}_1(\T_h)$, that is, $m = 1$ in \Cref{assum:NN}, on a structured mesh with $2N^2$ triangles. For the local Gram matrices, we use the basis of $\mathcal{P}_1(T)$ formed by the functions $1$, $(x_1 - x_{T,1})/h_T$ and $(x_2 - x_{T,2})/h_T$, where $\bx_T = (x_{T,1},x_{T,2})$ is the barycenter of $T$, and the integrals in \eqref{eq:EtaLocal} and $\rho$ are computed with a collapsed Gauss rule with $25$ points per element. Moreover, the error $\norm{\nabla(u_0 - u_\theta)}_D$ is computed on a mesh with $N = 64$ and $36$ points per element. We train with Adam (learning rate $10^{-3}$) followed by L-BFGS with a strong Wolfe line search, starting from the same Xavier initialization.

For $m = 1$, the constant $C_\Pi$ of \Cref{prop:NNBound} is not known explicitly, and we set $C_\Pi = 1$, as in \eqref{eq:EtaTot}. However, piecewise constant test functions give a bound without unknown constants. Indeed, let $v \in \V$, and let $\Pi_h$ be the projection of \Cref{assum:NN} with $m = 0$. By \eqref{eq:Localization} and the orthogonality of $v - \Pi_hv$ to $\mathcal{P}_0(\T_h)$, $\DP{F - B_0\sol{u}_\theta,v}_{\V^*,\V}$ is the sum over $T \in \T_h$ of $(\Pi_T^0\mathcal{R}_\theta,\Pi_T^0v)_T$ and $(\mathcal{R}_\theta - \Pi_T^0\mathcal{R}_\theta, v - \Pi_T^0v)_T$. We bound the sum of the first terms by the Cauchy--Schwarz inequality and that of the second ones as in the proof of \Cref{prop:NNBound}. Since $\norm{\Pi_hv}_D^2 + \norm{\nabla_hv}_D^2 \le \norm{v}_\V^2$, the Cauchy--Schwarz inequality in $\mathbb{R}^2$ then gives
\begin{equation}\label{eq:EtaGua}
    \eta(\sol{u}_\theta) \le \eta_{\mathrm{gua}}(\sol{u}_\theta) := \left(\sum_{T\in\T_h}\norm{\Pi_T^0\mathcal{R}_\theta}_T^2 + \frac{1}{\pi^2}\sum_{T\in\T_h}h_T^2\norm{\mathcal{R}_\theta - \Pi_T^0\mathcal{R}_\theta}_T^2\right)^{1/2}.
\end{equation}
The first sum in \eqref{eq:EtaGua} is $\eta_h(\sol{u}_\theta)^2$ for $m = 0$, by \eqref{eq:EtaLocal} with the basis $\{1\}$ of $\mathcal{P}_0(T)$, which is also contained in \cite[Th.~19]{Fuhrer2025Posteriori}. Hence, $\eta_{\mathrm{gua}}$ does not exceed the bound $\eta_h + \rho/\pi$ of \Cref{prop:NNBound} with $m = 0$. We evaluate $\eta_{\mathrm{gua}}$ for the networks trained with $m = 1$, on the mesh used in the training and with $81$ quadrature points per element, so that the quadrature is the only approximation in this bound.

\begin{figure}[htbp]
    \centering
    \includegraphics[width=\textwidth]{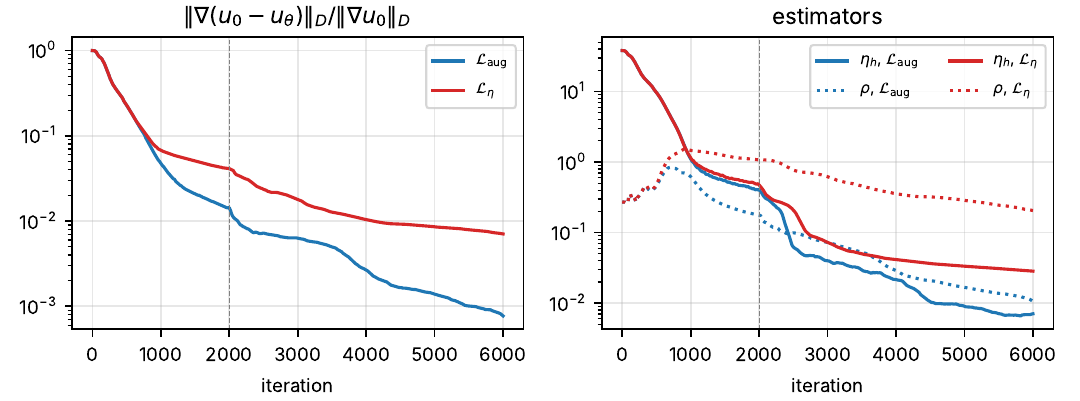}\par
    \caption{Experiment 4 (Problem 2, $N = 8$). Relative error (left) and estimators $\eta_h$ and $\rho$ (right) during training with $\mathcal{L}_\aug$ and $\mathcal{L}_\eta$. The vertical line marks the switch from Adam to L-BFGS.}
    \label{fig:NNTraining}
\end{figure}

\emph{Experiment 4: choice of the loss.} On the mesh with $N = 8$, we train with the losses \eqref{eq:Losses} for $2000$ Adam and $4000$ L-BFGS iterations. \Cref{fig:NNTraining} shows that both losses decrease $\eta_h$, whereas $\rho$ decreases by a factor of about $26$ with $\mathcal{L}_\aug$ and by less than $1.4$ with $\mathcal{L}_\eta$. At the end of training, the relative error is $7.7\times10^{-4}$ with $\mathcal{L}_\aug$ and $7.0\times10^{-3}$ with $\mathcal{L}_\eta$; all final values are listed in \Cref{tab:NN}. Moreover, with $\mathcal{L}_\eta$, the value of $\eta_h$ computed with $81$ quadrature points per element is twice the value used in training, while with $\mathcal{L}_\aug$ the two values differ by about $0.1\%$. Hence, in this case, $\mathcal{L}_\eta$ allowed the network to exploit the quadrature rule. With the values computed with $81$ points, the estimate $(1+C_{\mathtt{P}}^2)^{1/2}(\eta_h + \rho/\pi)$ of $\norm{\nabla(u_0 - u_\theta)}_D$, which follows from \Cref{prop:NNBound}, \eqref{eq:StabilityH1} for $b_0$ and \eqref{eq:HminusOne}, with $C_\Pi = 1$, exceeds this error by factors $3.1$ and $4.1$. Similarly, the bound $(1+C_{\mathtt{P}}^2)^{1/2}\eta_{\mathrm{gua}}$, which does not depend on the choice of $C_\Pi$, exceeds it by factors $2.9$ and $3.3$. For ten Xavier initializations, the relative error lies between $4.6\times10^{-4}$ and $2.8\times10^{-3}$ with $\mathcal{L}_\aug$ and between $5.5\times10^{-3}$ and $2.4\times10^{-2}$ with $\mathcal{L}_\eta$, and it is smaller with $\mathcal{L}_\aug$ for each of them, by factors between $3.8$ and $51$ with median $6.8$. The values of $\eta_h$ computed with $25$ and $81$ points differ by less than $0.2\%$ with $\mathcal{L}_\aug$ and by factors between $1.01$ and $17$ with $\mathcal{L}_\eta$.

\begin{table}[htbp]
    \centering
    \caption{Experiments 4 and 5 (Problem 2): number of iterations (it.), final values of the relative error $E_\rel := \norm{\nabla(u_0 - u_\theta)}_D/\norm{\nabla u_0}_D$ and of the estimators, computed with $25$ and, in the columns marked (81), with $81$ quadrature points per element, and ratios to $\norm{\nabla(u_0 - u_\theta)}_D$ of the estimate $(1+C_{\mathtt{P}}^2)^{1/2}(\eta_h + \rho/\pi)$ and, in the column marked (gua), of the bound $(1+C_{\mathtt{P}}^2)^{1/2}\eta_{\mathrm{gua}}$ with $\eta_{\mathrm{gua}}$ given by \eqref{eq:EtaGua}, both computed with $81$ points.}
    \label{tab:NN}
    \footnotesize
    \setlength{\tabcolsep}{2pt}
    \begin{tabular}{cccrcccccrr}
        \toprule
        Exp. & loss & $N$ & it. & $E_\rel$ & $\eta_h$ & $\eta_h$ (81) & $\rho$ & $\rho$ (81) & ratio & ratio (gua) \\
        \midrule
        4 & $\mathcal{L}_\aug$ & 8 & 6000 & $7.69\cdot10^{-4}$ & $7.07\cdot10^{-3}$ & $7.06\cdot10^{-3}$ & $1.06\cdot10^{-2}$ & $1.06\cdot10^{-2}$ & 3.13 & 2.86 \\
        4 & $\mathcal{L}_\eta$ & 8 & 6000 & $7.05\cdot10^{-3}$ & $2.84\cdot10^{-2}$ & $5.92\cdot10^{-2}$ & $2.06\cdot10^{-1}$ & $2.04\cdot10^{-1}$ & 4.06 & 3.25 \\
        \midrule
        5 & $\mathcal{L}_\aug$ & 4 & 4000 & $5.54\cdot10^{-4}$ & $3.32\cdot10^{-3}$ & $3.36\cdot10^{-3}$ & $1.82\cdot10^{-2}$ & $2.06\cdot10^{-2}$ & 4.13 & 3.72 \\
        5 & $\mathcal{L}_\aug$ & 8 & 2300 & $3.30\cdot10^{-4}$ & $3.93\cdot10^{-3}$ & $3.93\cdot10^{-3}$ & $6.77\cdot10^{-3}$ & $6.77\cdot10^{-3}$ & 4.25 & 3.53 \\
        5 & $\mathcal{L}_\aug$ & 16 & 2300 & $9.25\cdot10^{-5}$ & $1.48\cdot10^{-2}$ & $1.48\cdot10^{-2}$ & $7.39\cdot10^{-4}$ & $7.39\cdot10^{-4}$ & 37.59 & 37.02 \\
        \bottomrule
    \end{tabular}
\end{table}

\emph{Experiment 5: refinement of the test mesh.} We train with $\mathcal{L}_\aug$ on the meshes with $N = 4$, $8$ and $16$, using on each mesh the network obtained on the previous one as initial guess, with $2000$ Adam and $2000$ L-BFGS iterations on the first mesh and $300$ and $2000$ on the others. \Cref{tab:NN} shows that the relative error decreases at each refinement, to $9.2\times10^{-5}$ on the finest mesh, and that $\rho$ decreases by factors $2.7$ and $9.2$. Besides the weight $h_T$, the projection error of the residual is smaller on the finer mesh, and the network is trained further. In contrast, $\eta_h$ grows from $3.3\times10^{-3}$ to $1.5\times10^{-2}$. For a fixed network, $\eta_h$ cannot decrease under refinement, since the test spaces are nested; the networks compared here, however, are trained on each mesh. On the finest mesh, the estimate and the bound of $\norm{\nabla(u_0 - u_\theta)}_D$ in \Cref{tab:NN} exceed it by factors of $38$ and $37$. This is explained by the flux component of the error. Indeed, since $F = B_0\sol{u}_0$, the definition of $b_0$ and \Cref{lem:Duality} show that $\eta(\sol{u}_\theta)$ and the flux error $\nsk{\gamma_n(\nabla(u_0 - u_\theta))}$ differ by at most $\norm{\nabla(u_0 - u_\theta)}_D = 4.1\times10^{-4}$. Moreover, $\eta_h(\sol{u}_\theta) \le \eta(\sol{u}_\theta) \le \eta_{\mathrm{gua}}(\sol{u}_\theta)$, and, with $81$ quadrature points, both $\eta_h(\sol{u}_\theta)$ and $\eta_{\mathrm{gua}}(\sol{u}_\theta)$ are $1.48\times10^{-2}$ up to rounding. Hence, up to quadrature errors, the flux error is estimated to lie between $1.4\times10^{-2}$ and $1.6\times10^{-2}$, more than $30$ times the error of the gradient, and the bound of \Cref{prop:NNBound}, which controls both, is pessimistic for the latter. Finite element approximations do not show this effect in Experiment 1, where $\eta_h$ and $\norm{\nabla(u_0 - u_{0,h})}_D$ agree within $10\%$. For five initializations, the relative error on the finest mesh lies between $6.8\times10^{-5}$ and $1.5\times10^{-4}$. On the coarsest mesh, however, $\eta_h$ computed with $81$ points is, for three of them, more than three times the value used in the training, so that $\mathcal{L}_\aug$ does not exclude quadrature effects.

\begin{figure}[htbp]
    \centering
    \includegraphics[width=0.5\textwidth]{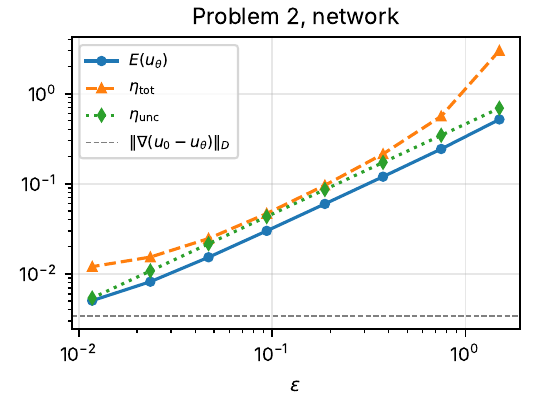}
    \caption{Experiment 6 (Problem 2, network trained with $\mathcal{L}_\aug$ on the mesh with $N = 8$). Error $E(u_\theta)$ with respect to the random solution, estimator \eqref{eq:EtaTot} and $\eta_\unc$ versus $\epsilon$, with $a_{\min} = 1 - \epsilon S_5$. The dashed line is the nominal error.}
    \label{fig:NNRandom}
\end{figure}

\emph{Experiment 6: the random problem.} Finally, we take the network trained with $\mathcal{L}_\aug$ in Experiment 4 as an approximation of the random solution, as in \Cref{cor:NNTotal}, for $\epsilon = 1.5\cdot2^{-i}$, $i = 0,\dots,7$, and $\overline{\epsilon} = \epsilon$. The reference is the Galerkin approximation of degree $4$ on the mesh with $N = 32$, and the integrals involving $u_\theta$ are computed with a quadrature rule of order $12$. \Cref{fig:NNRandom} shows that $E(u_\theta)$ decays linearly in $\epsilon$ until it approaches the nominal error $3.4\times10^{-3}$, and that $\eta_\tot$ follows this behavior. The effectivity index is $5.81$ for $\epsilon = 1.5$, where $a_{\min} \approx 0.23$, decreases to $1.56$ for $\epsilon \approx 0.094$, and increases to $2.38$ for the smallest $\epsilon$, where the nominal part dominates and the index approaches the ratio of about $3$ of Experiment 4. With $\eta_{\mathrm{gua}}$ in place of $\eta_h + \mu_\star$ in \eqref{eq:EtaTot}, the estimator contains no unknown constant, and its effectivity index is $5.81$, $1.55$ and $2.22$ for these three values of $\epsilon$.

\section{Conclusions}\label{sec:Conclusions}

We have analyzed minimum residual approximations of the elliptic problem with a small random perturbation of the diffusion coefficient, in the primal broken formulation, for general trial classes. For any approximation of the nominal solution, the root-mean-square error in the norm of the trial space is bounded from above by the dual norm of the nominal residual and the computable uncertainty estimator $\eta_\unc$ of \cite{GuignardNobilePicasso2016}, and from below by the dual norm and a computable uncertainty indicator. Moreover, $\eta_\unc$ is itself bounded by this error, up to an oscillation of the coefficients of the perturbation. Similar two-sided bounds hold for first-order approximations.

For finite element trial spaces with the Fortin operator of \cite{Demkowicz2013Primal,GopalakrishnanQiu2014}, these results give a priori rates $h^s + \epsilon$ for the nominal and $h^s + \epsilon^2$ for the first-order approximation, and a posteriori estimators whose spatial part is computed together with the solution. In the experiments, with the Fortin constant set to one and without the oscillation terms, their effectivity indices are between $1.1$ and $1.9$, and $\eta_\unc$ indicates when refining the mesh no longer reduces the error of the nominal approximation. For neural networks with the flux tied to the network output, the complementary part of the dual norm is bounded with the explicit constant $1/\pi$ on convex elements, and adding $\eta_\unc$ bounds the error of a network trained for the nominal problem as an approximation of the random solution. In our experiment, including the bound of the complementary part in the loss reduced the error for each of ten initializations, by a median factor of about seven.

Several questions remain open. Explicit values of the Fortin constant $C_{\mathtt{F}}$, of the constant $C_\Pi$ of the $L^2$ projection and of the trace constant $c_{\mathtt{tr}}$ would turn the estimators, with the oscillation terms included, into guaranteed bounds up to quadrature errors. Higher-order expansions and adaptive algorithms that balance the mesh size and the order of the expansion are left for future work.

\bibliographystyle{siamplain}
\bibliography{References}
\end{document}